\documentclass[11pt]{article}
\usepackage[a4paper,margin=1in]{geometry}
\usepackage{amsmath,amssymb,amsthm}
\numberwithin{equation}{section}
\usepackage[T1]{fontenc}
\usepackage{lmodern}
\usepackage{enumitem}
\usepackage{mathrsfs}
\usepackage{hyperref}
\hypersetup{
  pdftitle={The variational threshold and endpoint non-existence for the three-dimensional cubic--quintic Schr\"odinger equation},
  pdfauthor={Yue Zhang, Chenglin Wang}
}

\newtheorem{theorem}{Theorem}[section]
\newtheorem{proposition}[theorem]{Proposition}
\newtheorem{lemma}[theorem]{Lemma}
\theoremstyle{definition}

\theoremstyle{remark}

\newcommand{\R}{\mathbb R}
\newcommand{\dd}{\,\mathrm d}

\title{The variational threshold and endpoint non-existence for the
three-dimensional cubic--quintic Schr\"odinger equation}

\author{Yue Zhang \quad Chenglin Wang}

\date{}

\begin{document}
\maketitle

\begin{abstract}
We consider positive radial decaying solutions of the stationary
cubic--quintic Schr\"odinger equation in three space dimensions. The
competition between the quintic nonlinearity and its cubic perturbation
singles out a critical frequency. We determine this frequency explicitly
and prove that no such solution exists there. We further identify it as
the variational threshold: the Nehari level at this frequency coincides
with the pure quintic Talenti level, no ground state exists there, and
ground states occur for every smaller positive frequency. The endpoint
argument combines the sharp Sobolev inequality, the Carlen--Loss Nash
inequality, Pohozaev--Nehari identities, an explicit comparison barrier
built from rational envelopes, and a tail-mass criterion. The threshold
statement uses a separate argument based on truncated Talenti bubbles, a
second-order energy expansion after Nehari projection, and the
variational theory of Akahori--Ibrahim--Kikuchi--Nawa.
\end{abstract}

\section{Introduction}\label{sec:intro}

The object of this paper is the stationary Schr\"odinger equation
\begin{equation}\label{eq:orig}
-\Delta u+\omega u=|u|^2u+|u|^4u,\qquad x\in\R^3,\qquad \omega>0,
\end{equation}
together with its positive radial decaying solutions $u\in H^1(\R^3)$. In
the time-dependent problem these are exactly the standing waves of the
focusing cubic--quintic nonlinear Schr\"odinger equation
\cite{Cazenave2003}. For equations with combined power-type nonlinearities,
Tao, Visan and Zhang \cite{TaoVisanZhang2007} developed the local and global
well-posedness theory, described finite-time blow-up, and established
scattering in the energy space, including the defocusing energy-critical
endpoint; for the focusing endpoint they gave blow-up criteria. In dimension
three the quintic term corresponds to the critical Sobolev exponent
\cite{BN1983}, whereas the cubic term is subcritical. Berestycki and Lions
\cite{BerestyckiLions1983} proved existence of a positive radial ground
state for nonlinear scalar field equations $-\Delta u=f(u)$ under general
hypotheses on $f$. For the three-dimensional double-power equation
\[
-\Delta u+\omega u=|u|^{p-1}u+|u|^4u,\qquad x\in\R^3,\qquad 1<p\le3,
\]
existence, non-existence and qualitative properties of positive solutions
and ground states have been extensively studied. At low frequency in
dimension three, \cite{AIKNmemoir} proves existence and uniqueness of the
positive radial ground state for \(p\in(\frac{7}{3},5)\), which includes
\(p=3\). A central role is played
by the Talenti--Aubin profile
\begin{equation}\label{eq:W}
W(\rho)=\Bigl(\frac{3+\rho^2}{3}\Bigr)^{-\frac{1}{2}},
\end{equation}
which satisfies $-\Delta W=W^5$ in $\R^3$ and is extremal for the sharp
Sobolev constants \cite{Aubin1976,Talenti1976}. Matching the critical
quintic term against the subcritical cubic term determines the frequency
\begin{equation}\label{eq:omegac}
\omega_c:=\frac{3\pi^2}{64},
\end{equation}
at which a first-order Talenti--Fredholm perturbation is able to match the
tail of the operator linearized around $W$.

Whether a positive radial decaying solution of \eqref{eq:orig} can exist at
the critical frequency $\omega=\omega_c$ is the borderline case of the
threshold problem. Under the rescaling
$u(x)=\omega^{\frac{1}{4}}v(\omega^{\frac{1}{2}}x)$, equation \eqref{eq:orig} takes the form
\[
-\Delta v+v=t|v|^2v+|v|^4v,\qquad t:=\omega^{-\frac{1}{2}},
\]
so $\omega=\omega_c$ corresponds to $t=\omega_c^{-\frac{1}{2}}=\frac{8}{\pi\sqrt3}$.
Let $t_4^*$ denote the critical parameter in the normalization of
\cite{WeiWu2023}. Wei and Wu established that ground states exist for
$t>t_4^*$ and fail to exist for $0<t<t_4^*$, and left the endpoint case
open; see also \cite[Remark~1.1]{HKW2023} and
\cite[Remark~1.2(i)]{AIKSW2025}. In their Remark~3.1, Wei and Wu
conjecture that no ground state is present at $t=t_4^*$. We identify
$t_4^*=\omega_c^{-\frac{1}{2}}$ and settle the non-existence question at
$\omega=\omega_c$ for all positive radial decaying solutions, not only for
ground states. We also identify $\omega_c^{\mathcal N}=\omega_c$ by an
independent argument.

\begin{theorem}\label{thm:main}
Let $\omega_c=\frac{3\pi^2}{64}$.  The equation \eqref{eq:orig} with
$\omega=\omega_c$ has no positive radial decaying solution
$u\in H^1(\R^3)$.  Equivalently, for every $0<\beta\le\beta_*:=\frac{16}{3\pi^2}$,
the equation
\begin{equation}\label{eq:Q}
-\Delta Q+\omega_c\beta^2 Q=\beta Q^3+Q^5,\qquad Q(0)=1,
\end{equation}
has no positive radial decaying solution.
\end{theorem}

The equivalence asserted in Theorem~\ref{thm:main} is a consequence of the
rescaling $u(x)=A Q(A^2|x|)$ with $\beta=A^{-2}$, which is recalled in
Section~\ref{sec:prelim}; the restriction $\beta\le\beta_*$ follows from the
energy identity for \eqref{eq:Q} together with the Pohozaev identity, as
proved in Subsection~\ref{sec:inputs}.

To prepare for the second result, we attach to each $\omega>0$ the energy
functional and the Nehari functional
\[
\mathcal S_\omega(u):=\frac12\|\nabla u\|_2^2+\frac{\omega}{2}\|u\|_2^2
-\frac14\|u\|_4^4-\frac16\|u\|_6^6,\qquad
\mathcal N_\omega(u):=\|\nabla u\|_2^2+\omega\|u\|_2^2-\|u\|_4^4-\|u\|_6^6,
\]
and the corresponding Nehari level
\[
m_\omega^{\mathcal N}:=\inf\bigl\{\mathcal S_\omega(u):u\in H^1(\R^3)\setminus\{0\},\ \mathcal N_\omega(u)=0\bigr\}.
\]
We write $\Theta:=\frac{3\sqrt3\,\pi^2}{4}=\|W\|_6^6=\|\nabla W\|_2^2$ and
$m_\infty:=\frac{\Theta}{3}$, and define the threshold frequency by
\[
\omega_c^{\mathcal N}:=\sup\{\omega>0:\ m_\omega^{\mathcal N}<m_\infty\}.
\]
By a ground state at frequency $\omega$ we mean a minimizer of
$\mathcal S_\omega$ over the Nehari manifold $\{\mathcal N_\omega=0\}$.

Our second main result determines the variational threshold.

\begin{theorem}\label{thm:threshold}
One has $m_{\omega_c}^{\mathcal N}=m_\infty$ and
\[
\omega_c^{\mathcal N}=\omega_c=\frac{3\pi^2}{64}.
\]
No ground state exists at $\omega=\omega_c$; for every
$0<\omega<\omega_c$ the infimum $m_\omega^{\mathcal N}$ is attained by a
ground state; and for every $\omega\ge\omega_c$ one has
$m_\omega^{\mathcal N}=m_\infty$.
\end{theorem}

The proofs of the two theorems are independent and meet only in the final
variational conclusion. In particular, the proof of
Theorem~\ref{thm:main} at the endpoint does not use any input about the
variational threshold. In the opposite direction, the inequality
$m_\omega^{\mathcal N}<m_\infty$ for $0<\omega<\omega_c$, which is the
reverse of the threshold inequality, is proved separately in
Section~\ref{sec:threshold} by means of truncated Talenti bubbles and a
Nehari projection. Theorem~\ref{thm:main}, this inequality, and the
published variational results of \cite{AIKN2022} recalled in
Section~\ref{sec:threshold} then combine to yield
Theorem~\ref{thm:threshold}.

The proof of Theorem~\ref{thm:main} starts from the Pohozaev--Nehari
identities. Together with the regularity bound \(Q\le1\), they give the
amplitude bound \(\beta\le\beta_*\); the exact level-set moment formula is
used later for the tail-mass estimate. The sharp Sobolev and
Carlen--Loss Nash inequalities with coarse explicit constants then exclude
the upper band \(\beta\ge\frac15\). On the remaining band we compare \(Q\) with the explicit
perturbation
\[
\Phi(t)=w(t)-\beta V(t)+\beta^2g(t),\qquad
w(t)=(1+t^2)^{-\frac{1}{2}},\qquad g(t)=\frac{11}{50}\bigl(1-w(t)^2\bigr),
\]
where \(V\) solves the linearized equation explicitly. The comparison is
governed by a master-barrier lemma that uses a first bootstrap with
\(\mathcal Z(t)=\frac4{25}t^3\) and a second bootstrap lowering the threshold
\(M_1\) to \(M_2\). Monotonicity and convexity in \(\beta\) reduce the
verification to the single curve \(\beta=\beta_0(t)\), and explicit
rational envelopes of \(V\), obtained by Sturm comparison, turn the
remaining inequalities into elementary one-variable estimates on three
principal ranges. Finally, a tail-mass
estimate obtained from the global Talenti comparison and the exponential
tail extension, with the upper envelope integrated directly, produces the
contradiction on the single curve \(T(\beta)=\beta^{-\frac{1}{2}}\).

The main new ingredient in Theorem~\ref{thm:threshold} is the reverse
threshold inequality. To prove it, we fix $0<\omega<\omega_c$, form truncated Talenti
bubbles from $W_\varepsilon$ with a flat cutoff $\chi_\delta$, project them
onto the Nehari manifold, and expand the energy to second order in
$\varepsilon$. The coefficient of $\varepsilon^2$ is
$6\pi(\sqrt\omega+\omega\delta)-\Theta$, which is negative for sufficiently
small $\delta$ because $\Theta=6\pi\sqrt{\omega_c}$; consequently
$m_\omega^{\mathcal N}<\frac{\Theta}{3}$.

At fixed frequency, the known theory is governed by the Nehari threshold.
For this equation with \(1<p\le3\) and
\(\omega>0\), Akahori, Ibrahim, Kikuchi and Nawa
\cite[Theorems~1.1--1.2]{AIKN2022} prove that
$0<\omega_c^{\mathcal N}<\infty$. When
$0<\omega<\omega_c^{\mathcal N}$, the Nehari level $m_\omega^{\mathcal N}$
is strictly below the pure quintic Talenti level $m_\infty$ and is attained
by a ground state; when $\omega>\omega_c^{\mathcal N}$, one has
$m_\omega^{\mathcal N}=m_\infty$ and no ground state exists; and for
$p\in(1,3)$ the endpoint $\omega=\omega_c^{\mathcal N}$ still carries a ground
state. The cubic--quintic case $p=3$ behaves differently: here
\cite[Remark~1.3]{AIKN2022} leaves the endpoint $\omega=\omega_c^{\mathcal N}$
open. No explicit value of $\omega_c^{\mathcal N}$ was known. In the
focusing--focusing regime, Luo \cite{Luo2022} obtained a sharp
scattering threshold for the three-dimensional cubic--quintic equation, and
Hamano, Kikuchi and Watanabe \cite{HKW2023} studied threshold solutions at
low frequency.

Uniqueness of the positive radial ground state, and the classification of
positive solutions, are known in several complementary settings. For the
pure power equation \(-\Delta u+u=u^p\) in \(\R^N\), uniqueness is due to
Kwong \cite{Kwong1989} and to McLeod and Serrin \cite{McLeodSerrin1987}. For
the Sobolev-critical double-power equation with subcritical power
\(|u|^{p-1}u\), Akahori and Murata \cite{AIM2022} proved uniqueness of the
positive radial ground state at high frequency in dimension \(3\) for
\(p\in(3,5)\). At small frequency,
a classification of positive solutions for \(p\in(1,3)\) was given by
Akahori, Ibrahim, Kikuchi, Shibata and Wei \cite{AIKSW2025}, while for
\(p\in(\frac{7}{3},5)\) in dimension \(3\) uniqueness of the positive
radial ground state follows from \cite[Proposition~2.4(i)]{AIKNmemoir}.
For strictly subcritical double-power nonlinearities, Song and Zou
\cite{SongZou2026} proved uniqueness of positive solutions under
additional restrictions on the dimension and the exponents.

In contrast, D\'avila, del Pino and Guerra \cite{DavilaDelPinoGuerra2013}
showed that uniqueness can fail in \(\R^3\): for
\(-\Delta u+u=u^p+\lambda u^q\) with \(q\in(1,3)\), \(p\in(3,5)\),
\(\lambda>0\) sufficiently large, and \(p<5\) sufficiently close to \(5\),
there exist at least three positive radial decaying solutions.

For \(p=3\), Theorems~\ref{thm:main} and~\ref{thm:threshold} identify the
endpoint frequency with the variational threshold and determine the
behavior at and near that frequency.

\paragraph{Organization.}
Section~\ref{sec:prelim} collects the notation, performs the rescaling, and
supplies the analytic inputs used later in
Subsections~\ref{sec:inputs}--\ref{subsec:V}: regularity, the
Pohozaev--Nehari identities, the global Talenti comparison, the explicit
linearized barrier $V$, the Sturm lower bound, and the exponential tail
extension. Section~\ref{sec:endpoint} is devoted to Theorem~\ref{thm:main}. Its
Subsection~\ref{sec:upper} excludes the band \(\beta\ge\frac15\);
Subsection~\ref{sec:barrier} introduces the coarse envelopes and the
structural and derivative estimates;
Subsection~\ref{subsec:A} establishes the master-barrier inequalities on
three principal ranges, each on a single interval, and proves the master
barrier lemma; and Subsection~\ref{sec:tail} proves the tail-mass contradiction.
Section~\ref{sec:threshold} is independent of the
preceding sections: it proves the reverse threshold inequality and then,
using Theorem~\ref{thm:main} and the published variational results of
\cite{AIKN2022}, derives Theorem~\ref{thm:threshold}.

\section{Preliminaries and analytic inputs}\label{sec:prelim}

Let $u$ be a positive radial solution of \eqref{eq:orig} with $u(0)=A>0$,
and introduce the rescaled variables
\begin{equation}\label{eq:scaling}
\rho=A^2|x|,\qquad Q(\rho)=\frac{u(|x|)}{A},\qquad \beta:=A^{-2},\qquad
\alpha:=\omega A^{-4}=\omega\beta^2.
\end{equation}
Then \(Q\) satisfies \eqref{eq:Q} with \(Q(0)=1\), \(Q'(0)=0\). At the
endpoint \(\omega=\omega_c\) one has \(\alpha=\omega_c\beta^2\).
Conversely,
\(u(x)=AQ(A^2|x|)\) recovers \(u\) from \(Q\).

In the endpoint argument we argue by contradiction and assume throughout that
\eqref{eq:Q} possesses a positive radial decaying solution $Q$. Several
constants appear repeatedly:
\begin{equation}\label{eq:constants}
\omega_c=\frac{3\pi^2}{64},\qquad
\Lambda:=\frac{3\pi}{8},\qquad
\Theta:=\frac{3\sqrt3\,\pi^2}{4},\qquad
\beta_*:=\frac{16}{3\pi^2}=\frac1{4\omega_c}.
\end{equation}
Here \(\Theta=\|\nabla W\|_2^2=\|W\|_6^6\) for the Talenti profile
\eqref{eq:W}, and \(\Lambda=\lim_{t\to\infty}V(t)\).

The sharp Sobolev inequality in $\R^3$ is
\begin{equation}\label{eq:sobolev}
\|f\|_6^2\le\Theta^{-\frac{2}{3}}\|\nabla f\|_2^2,\qquad\text{equivalently}\qquad
L_6(f)\le\Theta^{-2}\Bigl(\int_{\R^3}|\nabla f|^2\Bigr)^3,
\end{equation}
with equality at $f=W$. The sharp Nash inequality of Carlen and Loss
\cite{CarlenLoss1993} takes the form
\begin{equation}\label{eq:nash}
\Bigl(\int_{\R^3}f^2\Bigr)^{\frac{5}{3}}
\le C_3\Bigl(\int_{\R^3}|\nabla f|^2\Bigr)\Bigl(\int_{\R^3}|f|\Bigr)^{\frac{4}{3}},\qquad
C_3:=\frac{5^{\frac53}3^{\frac23}}{12z^2\pi^{\frac23}},
\end{equation}
where \(z\) denotes the first positive root of \(\tan z=z\). In homogeneous
norms the same inequality reads
\[
\|f\|_2^{\frac{10}{3}}\le C_3\|\nabla f\|_2^2\|f\|_1^{\frac{4}{3}};
\]
when \(\|f\|_2=1\) this becomes
\(1\le C_3\|\nabla f\|_2^2\|f\|_1^{\frac{4}{3}}\).

It is convenient to work in the variables
\begin{equation}\label{eq:tvar}
t:=\frac{\rho}{\sqrt3},\qquad
w(t):=(1+t^2)^{-\frac{1}{2}},\qquad s(t):=w(t)^2=\frac1{1+t^2},
\end{equation}
and with the explicit linearized barrier $V$ introduced in
Subsection~\ref{subsec:V}. By construction \(V\) satisfies
\begin{equation}\label{eq:Vode}
(t^2V')'=t^2\bigl(3w^3-15w^4V\bigr),\qquad V(0)=V'(0)=0,
\end{equation}
and \(V(t)\to\Lambda\) as \(t\to\infty\). Its elementary properties are
gathered in Proposition~\ref{prop:Vprops}.

Our comparison function combines the Talenti profile \(w\), the linear
correction \(V\), and a quadratic correction \(g\). Put
\begin{equation}\label{eq:g}
g(t):=\frac{11}{50}\bigl(1-w(t)^2\bigr)=\frac{11t^2}{50(1+t^2)},\qquad
g_{\mathrm{der}}(t):=\frac13\Bigl(g''+\frac2t g'\Bigr)=\frac{11(3-t^2)}{75(1+t^2)^3},
\end{equation}
\begin{equation}\label{eq:Phi}
\Phi(t):=w(t)-\beta V(t)+\beta^2g(t),\qquad
\varphi(t):=w(t)-\beta V(t)=\Phi(t)-\beta^2g(t).
\end{equation}
Given lower and upper envelopes \(V_-\le V\le V_+\), we abbreviate
\begin{equation}\label{eq:phi_pm}
\varphi_-(t):=w(t)-\beta V_+(t),\qquad
\varphi_+(t):=w(t)-\beta V_-(t),\qquad
x_\pm(t):=w(t)V_\pm(t),
\end{equation}
\begin{equation}\label{eq:Astar}
\begin{gathered}
A_*(x):=\omega_c+3x-10x^2,\\
A_{\max}:=\max_{0\le x\le \frac{1}{5}}A_*(x)=\omega_c+\frac9{40},\qquad
A_{\mathrm{lo}}:=\min\{A_*(x_-),A_*(x_+)\}.
\end{gathered}
\end{equation}
The polynomial \(A_*\) arises from expanding \(w^3-5w^4V\) in powers of
\(x=wV\); \(A_{\max}\) and \(A_{\mathrm{lo}}\) are
its extreme values on the range of the envelopes. Writing a hypothetical
solution as \(Q=\Phi+h\) and expanding the residual yields the following two
explicit bounds:
\begin{equation}\label{eq:NE}
\begin{aligned}
N_E^+={}&\varphi_+A_{\max}+\beta^2 V_+^3(1+\beta V_+^2)-g_{\mathrm{der}}-f'(\varphi_-)g\\
&-\beta^2(3\beta\varphi_-+10\varphi_-^3)g^2
-\beta^4(10\varphi_-^2+\beta)g^3
-5\beta^6\varphi_-g^4-\beta^8g^5,
\end{aligned}
\end{equation}
\begin{equation}\label{eq:NEm}
\begin{aligned}
N_E^-={}&\varphi_-A_{\mathrm{lo}}+\beta^2 V_-^3(1-5x_+)+\beta^3 V_-^5-g_{\mathrm{der}}-f'(\varphi_+)g\\
&-\beta^2(3\beta\varphi_++10\varphi_+^3)g^2
-\beta^4(10\varphi_+^2+\beta)g^3
-5\beta^6\varphi_+g^4-\beta^8g^5,
\end{aligned}
\end{equation}
where
\begin{equation}\label{eq:fprime}
f'(u):=3\beta u^2+5u^4-\omega_c\beta^2,\qquad
M_1(t,\beta):=3\beta w(t)^2+5w(t)^4-\omega_c\beta^2.
\end{equation}
Here \(f'(u)\) is the derivative with respect to \(u\) of
\(u\mapsto\beta u^3+u^5-\omega_c\beta^2u\).
With the envelopes \(V_\pm\) we denote the corresponding expressions by
\(N_E^\pm(t,\beta)\). A sharper lower bound on one range is introduced
in Lemma~\ref{lem:sharp}. Lemma~\ref{lem:residual}
will establish
$N_E^-\le \bar N_\Phi\le N_E^+$, where
$\bar N_\Phi=\frac{\mathcal R(\Phi)}{\beta^2}$ is the normalized residual of the equation
for $\Phi$.

For \(V\) we use the following envelopes:
\begin{equation}\label{eq:Vhat}
V_-(t)=
\begin{cases}
\dfrac{2t^2}{5(1+t^2)},&0\le t\le\dfrac1{\sqrt3},\\[1mm]
\dfrac{11}{20}-\dfrac12 w,& \dfrac1{\sqrt3}\le t\le\sqrt5,\\[1mm]
\dfrac7{20},&t\ge\sqrt5,
\end{cases}
\end{equation}
\begin{equation}\label{eq:Vhatp}
V_+(t)=
\begin{cases}
\dfrac{t^2}{2},&0\le t\le\dfrac1{\sqrt3},\\[1mm]
\dfrac58-\dfrac12 w,&\dfrac1{\sqrt3}\le t\le\sqrt5,\\[1mm]
\dfrac3{20}+\dfrac{3t}{25},&\sqrt5\le t\le6,\\[1mm]
\min\Bigl\{\dfrac3{20}+\dfrac{3t}{25},\,U_3(t)\Bigr\},&t\ge6,
\end{cases}
\end{equation}
and, for \(t\ge6\),
\begin{equation}\label{eq:U3}
U_3(t):=\Lambda-\frac{5(\ln t-1)}{2t}.
\end{equation}
We also abbreviate \(U_2(t):=\frac3{20}+\frac3{25}t\) when \(t\ge\sqrt5\). At \(t=\frac{1}{\sqrt{3}}\), \(t=\sqrt5\), and \(t=6\), the right-hand branch is understood. Lemma~\ref{lem:envelope} shows that \(V_-\le V\le V_+\) on \([0,\infty)\).

The $(t,\beta)$-region in which the barrier estimates are carried out is
\begin{equation}\label{eq:domain}
\mathcal D:=\{(t,\beta):\ t>0,\ 0<\beta\le\beta_0(t)\},
\qquad
\beta_0(t):=\min\Bigl\{\dfrac15,t^{-2}\Bigr\}.
\end{equation}
Equivalently,
\(\mathcal D=\{(t,\beta):0<\beta\le\frac15,\ 0<t\le T(\beta)\}\) with
\begin{equation}\label{eq:Tbeta}
T(\beta):=\beta^{-\frac{1}{2}}.
\end{equation}
In the proof of the main theorem we restrict throughout to
\(0<\beta\le\frac15\) and \((t,\beta)\in\mathcal D\). Indeed,
\(t\le\beta^{-\frac{1}{2}}\) is equivalent to \(\beta\le t^{-2}\).

\subsection{Analytic inputs from the Talenti comparison}\label{sec:inputs}

Here we record the analytic properties of $Q$ and $V$ needed in the sequel.
They are consequences of the radial ODE, the maximum principle, Sturm
comparison, and the explicit formula for the barrier. The standard facts are
proved briefly, while the less standard ones receive complete proofs.

\begin{lemma}\label{lem:regularity}
Let $Q$ be a positive radial decaying solution of \eqref{eq:Q} with
$\alpha=\omega_c\beta^2$, where $\beta>0$ is arbitrary.  Then
$Q\in C^\infty([0,\infty))$ with $Q'(0)=0$, $0<Q(\rho)\le1$, $Q'(\rho)<0$ for $\rho>0$,
$Q$ decays exponentially as $\rho\to\infty$, and for $u=Q(\rho)\in(0,1)$
one has $R(u)=O(u\log(\frac{1}{u}))\to0$ and $Z(u)\to+\infty$ as $u\to0^+$.
In these formulas, \(\rho_Q(u)\) is the inverse of \(Q\) on \((0,1)\),
defined by \(Q(\rho_Q(u))=u\); its existence and strict decrease are
verified in the proof. We set
\begin{equation}\label{eq:RZ}
R(u):=\frac{\rho_Q(u)}{\rho_W(u)},\qquad
Z(u):=\frac{-u\rho_Q(u)Q'(\rho_Q(u))}{u^2(1-u^2)},
\qquad
\rho_W(u):=\sqrt{3(u^{-2}-1)}.
\end{equation}
\end{lemma}

\begin{proof}
The equation is a regular radial ODE with a smooth nonlinearity. Standard
local existence, radial regularity at the origin, and bootstrapping give
$Q\in C^\infty([0,\infty))$ with $Q'(0)=0$. Introduce
\[
\mathcal W(s):=\frac{\alpha}{2}s^2-\frac{\beta}{4}s^4-\frac16s^6,\qquad
E(\rho):=\frac12Q'(\rho)^2-\mathcal W(Q(\rho)).
\]
From \(\mathcal W'(s)=\alpha s-\beta s^3-s^5\) and
\(Q''+\frac2\rho Q'=\mathcal W'(Q)\) we obtain
\(E'=-\frac{2Q'^2}{\rho}\le0\), while \(E(\rho)\to0\) as \(\rho\to\infty\);
consequently \(E(\rho)\ge0\) for every \(\rho\ge0\). Evaluating at the
origin, where \(Q'(0)=0\), gives \(E(0)=-\mathcal W(1)\ge0\), hence
\(\alpha\le\frac{\beta}{2}+\frac{1}{3}<\beta+1\). It follows that
\(Q''(0)=\frac13(\alpha-\beta-1)<0\), so \(Q'(\rho)<0\) for small positive
\(\rho\). Suppose now that \(Q'\) vanishes somewhere on \((0,\infty)\), and
let \(\rho_1\) be the first such point. Then \(Q'<0\) on \((0,\rho_1)\), so
\(m:=Q(\rho_1)\in(0,1)\) and \(Q''(\rho_1)\ge0\). Evaluating the equation at
\(\rho_1\) gives \(Q''(\rho_1)=\alpha m-\beta m^3-m^5\), hence
\(\alpha\ge\beta m^2+m^4\). On the other hand, \(E(\rho_1)\ge0\) says
\(-\mathcal W(m)\ge0\), that is, \(\alpha\le\frac{\beta}{2}m^2+\frac13m^4\).
Combining the two bounds yields
\(\beta m^2+m^4\le\frac{\beta}{2}m^2+\frac13m^4\), which is impossible for
\(m>0\). Therefore \(Q'<0\) on \((0,\infty)\), and \(Q(0)=1\) gives
\(0<Q\le1\).

For exponential decay, fix $0<\eta<\lambda:=\beta\sqrt{\omega_c}$. Since
$Q(\rho)\to0$ as $\rho\to\infty$ and $Q'<0$, for large $\rho$ one has
$\beta Q^2+Q^4<\eta^2$ and $-\frac{2Q'}{\rho}>0$, so the equation implies
$Q''>(\lambda^2-\eta^2)Q$. Multiplying by $Q'<0$ and integrating from
$\rho$ to $\infty$ yields $Q'(\rho)^2\ge(\lambda^2-\eta^2)Q(\rho)^2$,
whence $-\frac{Q'}{Q}\ge\sqrt{\lambda^2-\eta^2}$ and exponential decay of $Q$. The
asymptotics of $R$ and $Z$ follow from $\rho_Q(u)=O(\log(\frac{1}{u}))$ and
$\rho_W(u)=\sqrt{3(u^{-2}-1)}$.
\end{proof}

We next recall the Pohozaev--Nehari identities for \eqref{eq:Q}.  Set
\[
M:=\int_{\R^3}Q^2\dd x,\qquad L_p:=\int_{\R^3}Q^p\dd x,\qquad
G:=\int_{\R^3}|\nabla Q|^2\dd x.
\]

\begin{proposition}\label{prop:pohozaev}
For every positive radial decaying solution of \eqref{eq:Q} with
$\alpha=\omega_c\beta^2$,
\begin{equation}\label{eq:pohozaev}
\beta L_4=4\omega_c\beta^2 M,\qquad G=3\omega_c\beta^2M+L_6.
\end{equation}
\end{proposition}

\begin{proof}
Multiplying \eqref{eq:Q} by $Q$ and integrating over $\R^3$ produces
\begin{equation}\label{eq:t2-1}
G+\alpha M=\beta L_4+L_6.
\end{equation}
If instead we multiply \eqref{eq:Q} by $x\cdot\nabla Q$ and integrate by
parts, or equivalently apply the standard Pohozaev identity
\cite{Pohozaev1965} to $-\Delta Q+\alpha Q=\beta Q^3+Q^5$, we arrive at
\begin{equation}\label{eq:t2-2}
\frac12 G+\frac32\alpha M=\frac34\beta L_4+\frac12L_6.
\end{equation}
Twice \eqref{eq:t2-2} minus \eqref{eq:t2-1} reads
\[
(G+3\alpha M)-(G+\alpha M)
=\Bigl(\frac32\beta L_4+L_6\Bigr)-(\beta L_4+L_6),
\]
whence $2\alpha M=\frac12\beta L_4$, that is,
$\beta L_4=4\alpha M=4\omega_c\beta^2M$. Inserting this into \eqref{eq:t2-1}
gives $G=3\alpha M+L_6$. All boundary terms disappear because $Q$ and its
derivatives decay exponentially.
\end{proof}

The amplitude bound $\beta\le\beta_*$ is now immediate. Lemma~\ref{lem:regularity},
which holds for every \(\beta>0\), gives \(Q\le1\) and hence \(L_4\le M\).
The first identity in \eqref{eq:pohozaev} also gives \(L_4=4\omega_c\beta M\).
Since \(M>0\), it follows that
\(\beta\le\frac{1}{4\omega_c}=\frac{16}{3\pi^2}=\beta_*\).

We shall further need the exact moment formula for \(L_p\). Let
\(u\mapsto\rho_Q(u)\) be the inverse of the strictly decreasing function
\(Q\). Then \(\rho_Q'(u)=\frac{1}{Q'(\rho_Q(u))}<0\) on \((0,1)\), since
differentiating \(Q(\rho_Q(u))=u\) yields
\(Q'(\rho_Q(u))\rho_Q'(u)=1\).

\begin{lemma}\label{lem:moment}
Let $Q$ be a positive radial decaying solution of \eqref{eq:Q}, and put
$R_1:=(1+\beta-\omega_c\beta^2)^{-\frac{1}{2}}$. For $p=4,6,8$ one has
\begin{equation}\label{eq:moment}
L_p=4p\sqrt3\,\pi\int_0^1 R(u)^3u^{p-4}(1-u^2)^{\frac{3}{2}}\dd u.
\end{equation}
Consequently, if $0<R(u)\le R_1$, then
\begin{equation}\label{eq:momentbounds}
L_4\le4\Theta R_1^3,\qquad L_6\le\Theta R_1^3,\qquad
L_8\le\frac{\Theta}{2}R_1^3.
\end{equation}
\end{lemma}

\begin{proof}
By the layer-cake formula and radial integration,
\[
L_p=4\pi\int_0^1u^p\rho_Q(u)^2(-\rho_Q'(u))\dd u.
\]
Differentiating $Q(\rho_Q(u))=u$ and using $R=\frac{\rho_Q}{\rho_W}$, together with
$p_Q=-\rho_Q^2Q'$ and $p_W=-\rho_W^2W'=\sqrt3(1-u^2)^{\frac{3}{2}}$, we obtain
\begin{equation}\label{eq:t2-3}
L_p=12\sqrt3\,\pi\int_0^1\frac{R^3}{Z}u^{p-4}\sqrt{1-u^2}\dd u.
\end{equation}
The level-set relation $\frac{R'}{R}=\frac{Z-1}{Z\,u(1-u^2)}$ yields
\begin{equation}\label{eq:t2-4}
\frac{R^3}{Z}=R^3-\frac13u(1-u^2)(R^3)'.
\end{equation}
Substituting \eqref{eq:t2-4} into \eqref{eq:t2-3} and integrating by parts
(the boundary terms vanish because $R(u)=O(u\log(\frac{1}{u}))$ at $0$ and
$(1-u^2)^{\frac{3}{2}}=0$ at $1$) gives \eqref{eq:moment}. Since \(R(u)\le R_1\), it follows directly that
\[
L_4\le16\sqrt3\,\pi R_1^3\int_0^1(1-u^2)^{\frac{3}{2}}\dd u
=16\sqrt3\,\pi R_1^3\cdot\frac{3\pi}{16}=4\Theta R_1^3,
\]
\[
L_6\le24\sqrt3\,\pi R_1^3\int_0^1u^2(1-u^2)^{\frac{3}{2}}\dd u
=24\sqrt3\,\pi R_1^3\cdot\frac{\pi}{32}=\Theta R_1^3,
\]
\[
L_8\le32\sqrt3\,\pi R_1^3\int_0^1u^4(1-u^2)^{\frac{3}{2}}\dd u
=32\sqrt3\,\pi R_1^3\cdot\frac{3\pi}{256}=\frac{\Theta}{2}R_1^3.
\]
\end{proof}

The next result is the global Talenti comparison. Its proof is carried out
with the level-set system in the variables $x=u^2$, $r=R^2$, $s=\frac{1}{Z}$, and
the full argument is deferred to Subsection~\ref{subsec:comparison}. We
record the statement here.

\begin{theorem}\label{thm:globalcomp}
Let $\omega=\omega_c$, $\alpha=\omega_c\beta^2$, $0<\beta\le\beta_*$, and
let $Q$ be a positive radial decaying solution of \eqref{eq:Q}.  Let
\[
R_1:=R_1(\beta):=(1+\beta-\omega_c\beta^2)^{-\frac{1}{2}}.
\]
Then $Z(u)>1$ and $R'(u)>0$ for $0<u<1$,
\[
0<R(u)<R_1<1\quad(0<u<1),\qquad \lim_{u\to1^-}R(u)=R_1,
\]
and consequently $0<Q(\rho)<W(\rho)$ for all $\rho>0$.
\end{theorem}

The proof of Theorem~\ref{thm:globalcomp} uses the level-set system and
three elementary ODE lemmas; both the system and the lemmas are recalled in
Subsection~\ref{subsec:comparison} for convenience.

We turn next to the linearized barrier $V$. Recall that
\begin{equation}\label{eq:U}
V(t)=\frac{3}{(1+t^2)^{\frac{3}{2}}}\Bigl[(t^2-1)A(t)-\frac{t^4-6t^2+1}{t}B(t)\Bigr],
\end{equation}
\begin{equation}\label{eq:AB}
A(t)=2-\frac12\ln(1+t^2)-\frac4{1+t^2}\Bigl(1-\frac1{2(1+t^2)}\Bigr),\qquad
B(t)=-\frac14\arctan t+\frac{t(3t^2+1)}{4(1+t^2)^2},
\end{equation}
Direct differentiation verifies \eqref{eq:Vode} and the regularity conditions
$V(0)=V'(0)=0$; this formula therefore gives the explicit solution of the
linearized equation $(t^2V')'=t^2(3w^3-15w^4V)$, as is shown in
Subsection~\ref{subsec:V}.

\begin{proposition}\label{prop:Vprops}
The function $V$ of \eqref{eq:U}--\eqref{eq:AB} satisfies:
\begin{enumerate}[label=(\roman*)]
\item $V\in C^\infty(0,\infty)$, $V(0)=V'(0)=0$, and
$V(t)\to\Lambda=\frac{3\pi}{8}$ as $t\to\infty$;
\item $0<V(t)<\Lambda$ and $V'(t)>0$ for $t>0$;
\item $V(t)\le \frac{t^2}{2}$ for $0\le t\le\frac{1}{\sqrt3}$;
\item $V(t)\ge\dfrac{2t^2}{5(1+t^2)}$ for $0\le t\le1$, and
$V(t)\ge\dfrac15$ for $t\ge1$;
\item $w(t)V(t)<\frac15$ for all $t>0$.
\end{enumerate}
\end{proposition}

Subsection~\ref{subsec:V} contains the proof of
Proposition~\ref{prop:Vprops}. There, item (iii) and the local part of
item (ii) follow by a first-exit argument; item (iv) comes from a Sturm
comparison with the explicit subsolution
$\frac{2t^2}{5(1+t^2)}$; and the global monotonicity in (ii), as well as
item (v), follow from the upper envelope comparison established in
Lemma~\ref{lem:envelope}. We shall use these properties without
further comment.

We also need an exponential tail extension valid for an arbitrary lower
barrier.

\begin{lemma}\label{lem:tailext}
Let $T>0$, $R=\sqrt3T$, let $\phi\in C^1([0,T])$ satisfy
\(\phi\ge0\), $\phi(T)>0$, and $Q(\rho)\ge\phi(\frac{\rho}{\sqrt3})$ for $0\le\rho\le R$.  Then
\[
Q(\rho)\ge\phi(T)R\,\frac{e^{-\lambda(\rho-R)}}{\rho}\qquad(\rho\ge R),
\]
where $\lambda=\beta\sqrt{\omega_c}$, and consequently
\begin{equation}\label{eq:Mminus}
M=\int_{\R^3}Q^2\dd x\ge
12\sqrt3\,\pi\int_0^Tt^2\phi(t)^2\dd t+\frac{16\sqrt3}{\beta}T^2\phi(T)^2.
\end{equation}
\end{lemma}

\begin{proof}
Set $\psi(\rho):=\frac{\phi(T)R e^{-\lambda(\rho-R)}}{\rho}$ and
$L:=-\Delta_\rho+\lambda^2$. Since $\frac{e^{-\lambda\rho}}{\rho}$ is a fundamental
solution, $L\psi=0$ for $\rho>R$, while $LQ=\beta Q^3+Q^5>0$. The difference
$h:=Q-\psi$ therefore satisfies $Lh>0$, $h(R)\ge0$, and
$h(\rho)\to0$ as $\rho\to\infty$. A negative interior minimum at some
$\rho_*>R$ would give $Lh(\rho_*)\le\lambda^2h(\rho_*)<0$, a contradiction;
hence $h\ge0$. Integrating $Q^2$ and changing variables by $\rho=\sqrt3t$,
\[
M\ge4\pi\int_0^R\rho^2\phi(\frac{\rho}{\sqrt{3}})^2\dd\rho
+4\pi\int_R^\infty\rho^2\psi(\rho)^2\dd\rho.
\]
The first term is $12\sqrt3\pi\int_0^Tt^2\phi(t)^2\dd t$. The second integral
equals
$4\pi\phi(T)^2R^2\int_R^\infty e^{-2\lambda(\rho-R)}\dd\rho
=\frac{2\pi R^2\phi(T)^2}{\lambda}$; inserting $R=\sqrt3T$ and
$\lambda=\beta\sqrt{\frac{3\pi^2}{64}}=\frac{\beta\sqrt3\pi}{8}$ turns it into
$\frac{16\sqrt3}{\beta}T^2\phi(T)^2$. This proves \eqref{eq:Mminus}.
\end{proof}

We finish this section with two elementary technical lemmas used in the
barrier comparison. The first describes $\Phi$ near $t=0$.

\begin{lemma}\label{lem:small}
Let $\Phi$ be as in \eqref{eq:Phi}.  Then $\Phi(0)=1$, $\Phi'(0)=0$, and
for $\beta>0$,
\[
Q(\sqrt3t)-\Phi(t)=\frac{25\omega_c-11}{50}\beta^2t^2+O(t^4)>0
\qquad (t\to0^+).
\]
\end{lemma}

\begin{proof}
Evaluating the radial equation at $\rho=0$, where $Q(0)=1$, gives
$Q(\sqrt3t)=1-\frac{1+\beta-\alpha}{2}t^2+O(t^4)$. Since
$w(t)=1-\frac12t^2+O(t^4)$ and $V(t)=\frac12t^2+O(t^4)$ (the latter by
$V(0)=V'(0)=0$ and \eqref{eq:Vode}), while
$\beta^2g(t)=\beta^2\frac{11}{50}t^2+O(t^4)$, we obtain
$\Phi(t)=1-\frac12(1+\beta-\frac{11}{25}\beta^2)t^2+O(t^4)$ and hence
\[
Q(\sqrt3t)-\Phi(t)=\frac{25\alpha-11\beta^2}{50}t^2+O(t^4)
=\frac{25\omega_c-11}{50}\beta^2t^2+O(t^4).
\]
Because $\omega_c>\frac{11}{25}$ and $\beta>0$, the right-hand side is
positive for small $t>0$.
\end{proof}

\begin{lemma}\label{lem:domain}
The descriptions \eqref{eq:domain}--\eqref{eq:Tbeta} of the allowed domain are
equivalent. Moreover, on $\mathcal D$ one has
$0\le\beta V(t)\le\frac25w(t)$ and $\Phi(t)\in(0,w(t)]$.
\end{lemma}

\begin{proof}
The equivalence is the identity \(t\le\beta^{-\frac{1}{2}}\iff\beta\le t^{-2}\)
together with \(\beta\le\frac15\). For the bounds, on
\(0<t<\frac1{\sqrt3}\), \(V_+\le t^2/2\) gives
\(\beta V_+\le t^2/10<2w/5\); on
\(\frac1{\sqrt3}\le t\le\sqrt5\), \(V_+\le\frac58-\frac w2\) and
\(\beta\le\frac15\) give
\(\beta V_+\le\frac18-\frac w{10}\le\frac{2w}{5}\), since
\(w\ge\frac1{\sqrt6}>\frac14\); and on \(t\ge\sqrt5\),
\(V_+\le U_2\le t/5\) and \(\beta\le t^{-2}\) give
\(\beta V_+\le\frac1{5t}\le\frac{2w}{5}\). Since \(V\le V_+\), this yields
\(\beta V\le\frac25w\), hence \(\varphi=w-\beta V\ge\frac35w>0\) and
\(\Phi=\varphi+\beta^2g>0\). Finally, \(V(t)\ge\frac{2t^2}{5(1+t^2)}
=\frac{20}{11}g(t)\) on \(0\le t\le1\), while \(V(t)\ge V(1)>\frac15\)
on \(t\ge1\) and \(\beta g(t)\le\frac{11}{50}\beta<\frac15\); in either case
\(\Phi\le w\).
\end{proof}

\subsection{The global Talenti comparison}\label{subsec:comparison}

Here we prove Theorem~\ref{thm:globalcomp}. Fix $\beta\in(0,\beta_*]$ and a
positive radial decaying solution $Q$ of \eqref{eq:Q}. Recall that
$W(\rho)=(1+\frac{\rho^2}{3})^{-\frac{1}{2}}$. For $u\in(0,1)$, let $\rho_Q(u)$ and
$\rho_W(u)=\sqrt{3(u^{-2}-1)}$ be the inverse functions of $Q$ and $W$, and
put
\[
R(u):=\frac{\rho_Q(u)}{\rho_W(u)},\qquad
Z(u):=\frac{-u\rho_Q(u)Q'(\rho_Q(u))}{u^2(1-u^2)}.
\]
Differentiating the inverse relation yields the exact level-set system
\begin{equation}\label{eq:tA-1}
\frac{R'}R=\frac{Z-1}{Zu(1-u^2)},\qquad
\frac{Z'}Z=\frac{1+Z(3u^2-1)-3Z\mathcal V}{Zu(1-u^2)},
\end{equation}
in which \(\mathcal V\) is the local level-set function
\[
\mathcal V:=\frac{R^2(\beta u^2+u^4-\alpha)}{u^2Z^2}.
\]

Now set $x:=u^2$, $r:=R^2$, $s:=\frac{1}{Z}$, and define
\begin{equation}\label{eq:tA-2}
h(x):=\beta+x-\frac{\alpha}{x},\qquad
\mathcal V=r\,h(x)\,s^2,\qquad
\mathcal G:=1-(x+s)+\mathcal V,\qquad D:=s+x-1.
\end{equation}
Since $r,s>0$, the sign of \(\mathcal V\) agrees with that of $h$. The
function $h$ has a unique positive root $x_*=\beta z_*$, where
$z_*:=\frac{\sqrt{1+4\omega_c}-1}{2}$. In the variables $x,r,s$ system
\eqref{eq:tA-1} becomes
\begin{equation}\label{eq:lvlsys}
r'=\frac{r(1-s)}{x(1-x)},\qquad
s'=\frac{s(1-s-3(x-\mathcal V))}{2x(1-x)},
\end{equation}
where the prime now denotes $\frac{d}{dx}$. Differentiating $s$ and $\mathcal V$ along
\eqref{eq:lvlsys} and using \(s=1-x+\mathcal V\) on $\{\mathcal G=0\}$ yields the
identities
\begin{equation}\label{eq:lvlGprime}
\mathcal G'\big|_{\mathcal G=0}=-\frac{(\beta x-2\alpha)\mathcal V}{hx^2},
\qquad
\mathcal G'-F=\frac{\mathcal G(6\mathcal V-s-2x)}{2x(1-x)},
\end{equation}
where $F:=\frac{\mathcal V\,(2\alpha-\beta x)}{hx^2}$. Finally, at
$x_m:=\frac{2\alpha}{\beta}=2\omega_c\beta$, the condition $\mathcal G(x_m)=0$
implies
\begin{equation}\label{eq:Gsecond}
\mathcal G''(x_m)=-\frac{\beta \mathcal V(x_m)}{h(x_m)x_m^2}<0.
\end{equation}

The behavior at the endpoints is as follows. Put
\(\gamma:=1+\beta-\alpha>1\). As \(x=u^2\to0^+\), Lemma~\ref{lem:regularity}
provides constants \(c,C>0\) such that \(-\frac{Q'}{Q}\ge c\) and
\(Q(\rho)\le Ce^{-c\rho}\) for large \(\rho\). Since \(u=Q(\rho_Q(u))\), we
deduce \(\rho_Q(u)\le c^{-1}\log(\frac{C}{u})=O(\log(\frac{1}{u}))\), whereas
\(\rho_W(u)=\sqrt{3(u^{-2}-1)}\). Because
\[
Z(u)=-\frac{\rho_Q(u)Q'(\rho_Q(u))}{u(1-u^2)}
\ge\frac{c\,\rho_Q(u)}{1-u^2}
\]
and \(\rho_Q(u)\to\infty\) as \(u\to0^+\), it follows that
\[
R(u)=\frac{\rho_Q(u)}{\rho_W(u)}=O(u\log(\frac{1}{u}))\to0,
\qquad Z(u)\to\infty,
\]
and consequently \(s=\frac{1}{Z}\to0\). At the other endpoint, \(Q(0)=1\),
\(Q'(0)=0\) and the radial equation yield
\(Q''(0)=\frac{\alpha-\beta-1}{3}=-\frac{\gamma}{3}\), while \(W''(0)=-\frac{1}{3}\). Inverting
the endpoint expansions of \(Q\) and \(W\) gives
\[
\rho_Q(u)=\sqrt{\frac{6(1-u)}{\gamma}}+O((1-u)^{\frac{3}{2}}),\qquad
\rho_W(u)=\sqrt{6(1-u)}+O((1-u)^{\frac{3}{2}}),
\]
so \(R(u)\to \gamma^{-\frac{1}{2}}=R_1\). Since \(r\to r_1<\infty\), the first
equation in \eqref{eq:lvlsys} forces \(s\to1\). To expand \(s\) and
\(\mathcal G\) near \(x=1\), write \(\varepsilon=1-x\) and
\[
s=1+A\varepsilon+O(\varepsilon^2),\qquad
r=r_1(1+C\varepsilon+O(\varepsilon^2)),\qquad r_1:=\gamma^{-1};
\]
the first equation in \eqref{eq:lvlsys} gives \(C=A\), after which
\(h(x)=\gamma-(1+\alpha)\varepsilon+O(\varepsilon^2)\) and
\(\mathcal V=r\,h\,s^2\) give \(\mathcal V=1+B\varepsilon+O(\varepsilon^2)\)
with \(B=3A-\frac{1+\alpha}{\gamma}\). Comparing the \(\varepsilon\)-coefficients
in the second equation of \eqref{eq:lvlsys} gives
\(-A=\frac{3-A+3B}{2}\), hence
\[
A=-\frac{3(\beta-2\alpha)}{10\gamma}=-\frac{c_Z}{2},
\qquad c_Z:=\frac{3(\beta-2\alpha)}{5\gamma}>0.
\]
Consequently
\begin{equation}\label{eq:endpoints}
s\to0,\ R\to0,\ Z\to\infty\quad(x\to0^+),\qquad
s=1-\frac{c_Z}{2}(1-x)+O((1-x)^2),
\end{equation}
\[
\mathcal G=\frac{2(\beta-2\alpha)}{5\gamma}(1-x)+O((1-x)^2)>0
\quad(x\to1^-).
\]

\begin{lemma}\label{lem:lvlD}
For every $x\in(0,x_*]$ one has $D(x)=s(x)+x-1<0$, equivalently
$Z(u)>(1-u^2)^{-1}$ and $(1-u^2)^{-1}>1$.
\end{lemma}

\begin{proof}
On $\{D=0\}$ one has $s=1-x$, and \eqref{eq:lvlsys} gives
$D'|_{\{D=0\}}=\frac{3\mathcal V}{2x}$. For $0<x<x_*$ we have $h<0$, so
$\mathcal V<0$ and $D'<0$ on $\{D=0\}$. As $x\to0^+$, $s\to0$ and hence
$D\to-1$. Suppose $D$ had a first zero $x_0\in(0,x_*)$; then $D<0$ on
$(0,x_0)$ while $D'(x_0)\ge0$, contradicting
$D'(x_0)=\frac{3\mathcal V(x_0)}{2x_0}<0$. Thus $D<0$ on $(0,x_*)$ and
$D(x_*)\le0$.

At $x_*$ we have $h(x_*)=0$. If $D(x_*)=0$, then $s(x_*)=1-x_*$ and
$\mathcal V(x_*)=0$, so the formula for $D'$ on $\{D=0\}$ yields
$D'(x_*)=0$. Differentiating the equation for $D'$ along the solution at
$(x_*,1-x_*,0)$ gives
$D''(x_*)=\frac{3}{2x_*}r(x_*)s(x_*)^2h'(x_*)>0$. Together with
$D'(x_*)=0$, this implies $D'<0$ just to the left of $x_*$. Since
$D(x_*)=0$, it follows that $D(x)>0$ there, contradicting
$D<0$ on $(0,x_*)$. Hence $D(x_*)<0$. Since
$s<1-x<1$, the assertion follows.
\end{proof}

\begin{lemma}\label{lem:lvlG}
For every $x\in(x_*,1)$ one has $\mathcal G(x)=1-x-s+\mathcal V>0$.
\end{lemma}

\begin{proof}
By Lemma~\ref{lem:lvlD}, $\mathcal G(x_*)=1-x_*-s(x_*)=-D(x_*)>0$.
We examine three intervals.

On $(x_*,x_m)$ we have $x<x_m=\frac{2\alpha}{\beta}$, hence
$\beta-\frac{2\alpha}{x}<0$. On $\{\mathcal G=0\}$ this gives $h>0$ and
$\mathcal V>0$, so \eqref{eq:lvlGprime} yields $\mathcal G'>0$. If
$\mathcal G$ had a first zero $x_0\in(x_*,x_m)$, then $\mathcal G'(x_0)\le0$,
a contradiction. Thus $\mathcal G>0$ on $(x_*,x_m)$ and
$\mathcal G(x_m)\ge0$.

If $\mathcal G(x_m)=0$, then \eqref{eq:lvlGprime} gives
$\mathcal G'(x_m)=0$ and \eqref{eq:Gsecond} gives
$\mathcal G''(x_m)<0$. Thus $\mathcal G'>0$ just to the left of $x_m$;
since $\mathcal G(x_m)=0$, we get $\mathcal G(x)<0$ there, contradicting
$\mathcal G>0$ on $(x_*,x_m)$. Hence $\mathcal G(x_m)>0$.

On $(x_m,1)$, the set $\{\mathcal G=0\}$ is characterized by
$\beta-\frac{2\alpha}{x}>0$ together with $h>0$ and $\mathcal V>0$, so
$\mathcal G'<0$ there. The endpoint expansion gives $\mathcal G>0$ near
$x=1$. If $\mathcal G$ vanished somewhere in $(x_m,1)$, let $x_0$ be its
largest zero there. Then $\mathcal G(x_0)=0$ and $\mathcal G>0$ on
$(x_0,1)$, forcing $\mathcal G'(x_0)\ge0$, which contradicts
$\mathcal G'(x_0)<0$. Therefore $\mathcal G>0$ on $(x_m,1)$.
\end{proof}

\begin{lemma}\label{lem:lvlS}
For every $x\in(0,1)$ one has $s(x)<1$, equivalently $Z(u)>1$ for all
$u\in(0,1)$.
\end{lemma}

\begin{proof}
On the level set $s=1$ we have $1-3x-s+3\mathcal V=3(\mathcal V-x)$ and
$\mathcal G|_{s=1}=\mathcal V-x$, so \eqref{eq:lvlsys} gives
\[
s'\big|_{s=1}=\frac{3\mathcal G|_{s=1}}{2x(1-x)}.
\]
For $x\in(x_*,1)$, Lemma~\ref{lem:lvlG} gives $\mathcal G>0$, hence
$s'|_{s=1}>0$ there. Lemma~\ref{lem:lvlD} gives $s(x_*)<1-x_*<1$, and the
endpoint expansion shows that $s<1$ near $x=1$. Suppose
$\{x\in(x_*,1):s(x)>1\}$ were nonempty, and let $(a,b)$ be a connected
component. Then $s(a)=s(b)=1$ and $s>1$ on $(a,b)$, so
$s'(b)=\lim_{x\to b^-}\frac{s(b)-s(x)}{b-x}\le0$, contradicting
$s'|_{s=1}>0$ at $b$. Thus $s\le1$ on $(x_*,1)$. If $s(x_0)=1$ for some
$x_0\in(x_*,1)$, then $s'(x_0)>0$, which implies $s(x_0+\varepsilon)>1$ for
small $\varepsilon>0$, again a contradiction. Hence $s<1$ on $(x_*,1)$;
together with $s<1$ on $(0,x_*]$ this proves the lemma.
\end{proof}

\begin{proof}[Proof of Theorem~\ref{thm:globalcomp}]
By Lemma~\ref{lem:lvlS}, $s<1$ on $(0,1)$, that is, $Z>1$. From
\eqref{eq:tA-1},
\[
\frac{R'}R=\frac{1-s}{u(1-u^2)}>0,
\]
so $R$ is strictly increasing on $(0,1)$. The endpoint expansion gives
$R(0^+)=0$ and $R(u)\to R_1$ as $u\to1^-$, where
$R_1=(1+\beta-\alpha)^{-\frac{1}{2}}$. Hence $0<R(u)<R_1$ for $0<u<1$. Moreover
$\beta-\alpha=\beta(1-\omega_c\beta)>0$, so $R_1<1$. Translating back to
$\rho_Q$ and $\rho_W$ as in the statement gives $Q(\rho)<W(\rho)$ for
all $\rho>0$.
\end{proof}

\subsection{The barrier \texorpdfstring{$V$}{V}: explicit formula and elementary properties}\label{subsec:V}

Here we verify the properties of $V$ collected in
Proposition~\ref{prop:Vprops}. Write
$q=1+t^2$ and recall from \eqref{eq:U}--\eqref{eq:AB} that
\[
V(t)=\frac{3}{q^{\frac{3}{2}}}\Bigl[(t^2-1)A(t)-\frac{t^4-6t^2+1}{t}B(t)\Bigr],
\]
\[
A(t)=2-\frac12\ln q-\frac4q\Bigl(1-\frac1{2q}\Bigr),\qquad
B(t)=-\frac14\arctan t+\frac{t(3t^2+1)}{4q^2}.
\]

\paragraph{Verification of the ODE and regularity.}
Differentiating $A$ and $B$ yields
\[
A'(t)=-\frac{t(t^4-6t^2+1)}{q^3},\qquad
B'(t)=\frac{t^2(1-t^2)}{q^3}.
\]
Substitution into $(t^2V')'=t^2(3w^3-15w^4V)$ shows that the two sides
agree as rational functions of $t,q,\ln q,\arctan t$: the coefficients of
$\ln q$ and $\arctan t$ cancel identically, and the remaining rational
identity is immediate. The small-$t$ expansion of $A,B$ gives
$V(t)=\frac{t^2}{2}+O(t^4)$ as $t\to0$, so $V(0)=V'(0)=0$ and
$V\in C^\infty(0,\infty)$. As \(t\to\infty\),
\(A(t)=2-\ln t+O(t^{-2})\), \(B(t)=-\frac{\pi}{8}+t^{-1}+O(t^{-3})\) and
\(q=t^2(1+O(t^{-2}))\); inserting these asymptotics in \eqref{eq:U} gives
\[
V(t)=\Lambda+\frac{3(1-\ln t)}{t}+O(t^{-2}),
\qquad \Lambda=\frac{3\pi}{8}.
\]
Thus \(V(t)\to\Lambda\). This establishes (i) together with the regularity
assertions.

\paragraph{Positivity and monotonicity.}
From \(V(0)=V'(0)=0\) and \eqref{eq:Vode} we obtain
\(V(t)=\frac12t^2-\frac35t^4+O(t^6)\) as \(t\to0^+\), so some right
neighbourhood of \(0\) is contained in \(\{t>0:0<V(t)\le \frac{t^2}{2}\}\). On
$(0,\frac1{\sqrt3}]$ we argue by first exit. Suppose that $(0,s]$ with
$s\le \frac1{\sqrt3}$ is the first interval on which $V$ leaves the region
$\{V>0,\ V\le \frac{t^2}{2}\}$. Taking $t\le\frac{1}{\sqrt3}$ gives
$V\le \frac{t^2}{2}$ and $\frac{t^2}{2}\le\frac{1}{6}$, while $w\le1$; hence $5wV\le\frac{5}{6}<1$. Therefore
$(t^2V')'=t^2(3w^3-15w^4V)\ge0$ and $V'\ge0$, which implies
$V(s)\ge V(\frac{s}{2})>0$; moreover $V(s)<\frac{s^2}{2}$, because $(t^2V')'<3t^2$
gives $V'<t$. This is a contradiction. Thus $V>0$, $V'>0$ and
$V\le \frac{t^2}{2}$ on $(0,\frac1{\sqrt3}]$.

Once the upper comparison \(V\le V_+\) of Lemma~\ref{lem:envelope} is
proved, part (c) of that proof yields \(V(t)<\sqrt{1+t^2}/5=1/(5w)\) for
every \(t>0\). Since \(V'(0)=0\), the identity
\[
(t^2V')'=3t^2(1+t^2)^{-2}\bigl(\sqrt{1+t^2}-5V\bigr)
\]
then gives \(V'>0\) on \((0,\infty)\). Consequently \(V>0\) for all \(t>0\),
and the limit \(\Lambda\) gives \(V<\Lambda\). This proves (ii) and (iii).
The proof of (iv) is given next, while (v) follows from the strict bound
\(V<\sqrt{1+t^2}/5\) just recalled.

\paragraph{Sturm lower bound.}
We prove (iv) by Sturm comparison. Put
\[
\psi(t):=\frac{2t^2}{5(1+t^2)},\qquad
S(t):=\frac{1-t^2}{2(1+t^2)^{\frac{3}{2}}}=\frac12w+tw'.
\]
Differentiating \(S\) shows that
\[
(t^2S')'+15t^2w^4S=0,\qquad S>0\ \text{on }(0,1),\qquad S(1)=0.
\]
The function $\psi$ satisfies
\[
(t^2\psi')'=t^2\bigl(3w^3-15w^4\psi\bigr)-t^2\widetilde\eta(t),
\]
where, with $s_0:=\sqrt{1+t^2}\ge1$,
\[
\widetilde\eta(t)=\frac{1}{s_0^4}\left[3s_0-\frac25\Bigl(13-\frac7{s_0^2}\Bigr)\right]\ge0,
\]
because $15s_0^3-26s_0^2+14\ge0$ for $s_0\ge1$: its derivative is
$s_0(45s_0-52)$, at the minimum $s_0=\frac{52}{45}$ it equals
$15(\frac{52}{45})^3-26(\frac{52}{45})^2+14>0$, and at $s_0=1$ it equals $3$.
Consequently $y:=V-\psi$ satisfies
\[
(t^2y')'+15t^2w^4y\ge0.
\]
Then
\[
\bigl(t^2(Sy'-yS')\bigr)'=S\bigl[(t^2y')'+15t^2w^4y\bigr]\ge0.
\]
As $t\to0^+$, $V=\frac12t^2+O(t^4)$ and $\psi=\frac25t^2+O(t^4)$, so
$y=\frac1{10}t^2+O(t^4)$, $S=\frac12+O(t^2)$ and
$t^2(Sy'-yS')\to0$. Hence $Sy'-yS'\ge0$, that is, $(\frac{y}{S})'\ge0$; since
$y>0$ near $0$, this gives $y\ge0$ on $(0,1)$, with strict inequality by
the strict form of ODE comparison. Thus $V\ge\psi$ on $[0,1]$, and in
particular $V(1)\ge\frac{1}{5}$. Since $V'>0$ for $t\ge1$, also $V(t)\ge\frac{1}{5}$ for
$t\ge1$. This proves (iv).

We shall also use the following Sturm comparison criterion. Put
\[
\mathcal L y:=(t^2y')'+15t^2(1+t^2)^{-2}y,\qquad
R_0:=3t^2(1+t^2)^{-\frac32}.
\]
Then \(\mathcal L V=R_0\). Two explicit solutions of \(\mathcal L Y=0\) are
\[
S(t)=\frac{1-t^2}{2(1+t^2)^{\frac32}},\qquad
T_0(t)=-\frac{2(t^4-6t^2+1)}{t(1+t^2)^{\frac32}},
\]
which satisfy \(t^2(T_0S'-T_0'S)=-1\). Thus \(S>0\) on \((0,1)\), \(T_0>0\) on
\((1,1+\sqrt2)\), and \(S/T_0\) decreases from \(+\infty\) to \(0\) on
\((1+\sqrt2,\infty)\).

\begin{lemma}\label{lem:sturmcompare}
Let \(I\) be an interval and let \(Y>0\) solve \(\mathcal L Y=0\) on \(I\).
Put \(y:=V-U\) and
\[
F(t):=t^2\bigl(Y(t)y'(t)-y(t)Y'(t)\bigr).
\]
Then \(F'=Y(\mathcal L V-\mathcal L U)\). Consequently:
\begin{enumerate}
\item if \(\mathcal L U\le R_0\) on \(I\), and \(y(t_0)\ge0\),
\(F(t_0)>0\) for some \(t_0\in I\), then \(y>0\) on
\(I\cap(t_0,\infty)\);
\item if \(\mathcal L U\ge R_0\) on \(I\), and \(y(t_0)\le0\),
\(F(t_0)<0\), then \(y<0\) on \(I\cap(t_0,\infty)\).
\end{enumerate}
The same conclusions hold at an endpoint by taking limits.
\end{lemma}

\begin{proof}
Since \(\mathcal L Y=0\), expanding \(F'\) and using
\(t^2Y''+2tY'=-15t^2w^4Y\) yields
\[
F'=Y(t^2y''+2ty'+15t^2w^4y)=Y(\mathcal L V-\mathcal L U).
\]
Thus \(F\) is monotone in the indicated direction, and since
\[
\Bigl(\frac yY\Bigr)'=\frac{F}{t^2Y^2},
\]
the sign of \(y/Y\) is preserved, proving the lemma.
\end{proof}

\begin{lemma}\label{lem:envelope}
For every \(t\ge0\), \(V_-(t)\le V(t)\le V_+(t)\).
\end{lemma}

\begin{proof}
Put
\[
U_-:=\frac{11}{20}-\frac12w,\qquad
U_+:=\frac58-\frac12w.
\]

\emph{(a) Lower comparison.} Substitution gives
\[
\mathcal L U_-=t^2w^4\Bigl(\frac{33}{4}-6w\Bigr)\le R_0,
\]
because \(8w^2-11w+4>0\), whose discriminant is negative.

On \([\frac1{\sqrt3},1]\) we use \(S>0\). Evaluating the explicit formula
for \(V\) at \(t=\frac1{\sqrt3}\) gives
\[
V\Bigl(\frac1{\sqrt3}\Bigr)>U_-\Bigl(\frac1{\sqrt3}\Bigr),\qquad
V'\Bigl(\frac1{\sqrt3}\Bigr)>U_-'\Bigl(\frac1{\sqrt3}\Bigr).
\]
Thus \(V\ge U_-\) on \([\frac1{\sqrt3},1]\) by
Lemma~\ref{lem:sturmcompare}.

On \([1,\sqrt5]\) we use \(T_0>0\). The same evaluation at \(t=1\) yields
\[
V(1)>U_-(1),\qquad V'(1)>U_-'(1).
\]
Thus \(V\ge U_-\) on \([1,\sqrt5]\).

On \([0,\frac1{\sqrt3}]\), the lower bound
\(V\ge 2t^2/[5(1+t^2)]\) is part of
Proposition~\ref{prop:Vprops}(iv). The range \(t\ge\sqrt5\) is
completed in part (c) below, after positivity of \(V'\) is established.

\emph{(b) Upper comparison.} Substitution gives
\[
\mathcal L U_+=t^2w^4\Bigl(\frac{75}{8}-6w\Bigr).
\]
Hence \(\mathcal L U_+\ge R_0\) is equivalent to
\(48w^2-75w+24\le0\), whose roots satisfy
\[
w_0=\frac{25-\sqrt{113}}{32}<\frac12,\qquad
w_1=\frac{25+\sqrt{113}}{32}>1.
\]
In particular \(U_+\) is a supersolution whenever \(w\ge\frac12\), that
is, for \(t\le\sqrt3\).

On \([\frac1{\sqrt3},1]\), evaluation at \(t=\frac1{\sqrt3}\) gives
\(V<U_+\) and \(F<0\); hence \(V\le U_+\) there.

On \([1,\frac75]\) put \(U_1:=\frac1{100}+\frac{23}{100}t\). Substitution
in \(\mathcal L\) gives \(\mathcal L U_1\ge R_0\). Since \(T_0>0\), the
values at \(t=1\) satisfy
\[
V(1)<U_1(1),\qquad V'(1)<U_1'(1),
\]
so \(V\le U_1\) there. Moreover \(U_+-U_1\) is decreasing and positive at
\(t=\frac75\); hence \(V\le U_+\) on \([1,\frac75]\).

On \([\frac75,\sqrt3]\), \(U_+\) is a supersolution. Evaluation of the
explicit formulas at \(t=\frac75\) gives \(V<U_+\) and \(F<0\); hence
\(V\le U_+\) there.

On \([\sqrt3,2]\), put \(U_{2,-}:=\frac{23}{100}+\frac2{25}t\).
Substitution gives \(\mathcal L U_{2,-}\ge R_0\). At \(t=\sqrt3\), the
explicit formula for \(V\) gives \(V(\sqrt3)<U_{2,-}(\sqrt3)\) and
\(F(\sqrt3)<0\). Hence \(V\le U_{2,-}\) on \([\sqrt3,2]\). Moreover
\(U_+-U_{2,-}\) is increasing on \([\sqrt3,2]\) and positive at
\(t=\sqrt3\), so \(U_{2,-}\le U_+\).

On \([2,\sqrt5]\), put \(U_{2,+}:=\frac3{20}+\frac3{25}t\). One has
\(\mathcal L U_{2,+}\ge R_0\) for \(t\ge1\). At \(t=2\),
\[
V(2)<U_{2,+}(2),\qquad V'(2)<U_{2,+}'(2),\qquad
|V(2)-U_{2,+}(2)|<\frac1{25},\qquad
V'(2)-U_{2,+}'(2)<-\frac1{100}.
\]
For \(2<t<1+\sqrt2\), the first two inequalities and \(T_0>0\) give \(F<0\).
For \(t\ge1+\sqrt2\), put \(c_R:=S(R)/T_0(R)>0\), \(Z_R:=c_RT_0-S\), with
\(R>t\). Then \(Z_R>0\) on \((1+\sqrt2,R)\), and evaluating at \(t=2\)
gives
\[
\frac{Z_R'(2)}{Z_R(2)}\le\frac{-S'(2)}{-S(2)}<\frac17
\]
whenever \(Z_R'(2)>0\). Together with the two size bounds at \(t=2\),
this yields \(F<0\) uniformly in \(R\). Letting \(R\to\infty\) shows
\(V\le U_{2,+}\) on \([2,\infty)\). Finally \(U_+-U_{2,+}\) is decreasing on
\([2,\sqrt5]\) and positive at \(t=\sqrt5\), so \(U_{2,+}\le U_+\) there.

It remains to prove \(V\le U_3\) for \(t\ge6\). Put
\(u=\frac1t\le\frac16\), \(q=1+u^2\), and
\(z=\ln t=-\ln u\). Rewriting \eqref{eq:U}--\eqref{eq:AB} in the
variable \(u\) gives
\[
V=\frac{3u^3}{q^{\frac32}}
\left[\frac{1-u^2}{u^2}A(u)-\frac{1-6u^2+u^4}{u^3}B(u)\right],
\]
where
\[
A(u)=2-\Bigl(z+\frac12\ln q+\frac{4u^2}{q}\Bigl(1-\frac{u^2}{2q}\Bigr)\Bigr),
\qquad
B(u)=-\frac14\Bigl(\frac\pi2-\arctan u\Bigr)+\frac{u(3+u^2)}{4q^2}.
\]
In \(U_3-V\), the coefficient of \(z\) equals
\[
\frac{u}{2q^{\frac32}}\bigl[6(1-u^2)-5q^{\frac32}\bigr]>0,
\]
because \(q^{\frac32}\le1+2u^2\) gives
\(6(1-u^2)-5q^{\frac32}\ge1-16u^2>0\). Replacing \(z\) by
\(z_0:=\ln6\) therefore decreases the difference. Denote the resulting
difference by \(D\), and put
\[
A_0(u):=2-\frac12\ln q-\frac{4u^2}{q}\Bigl(1-\frac{u^2}{2q}\Bigr).
\]
Using \(A=A_0-z_0\),
\(B=-\frac\pi8+\frac14\arctan u+\frac{u(3+u^2)}{4q^2}\), and
\[
1-\frac{1-6u^2+u^4}{q^{\frac32}}
=u^2\Bigl(\frac8{q^{\frac32}}-\frac1{1+\sqrt q}\Bigr),
\]
we obtain
\[
\begin{aligned}
\frac{D}{u}={}&\frac52
+z_0\Bigl(-\frac52+\frac{3(1-u^2)}{q^{\frac32}}\Bigr)
-\frac{3(1-u^2)}{q^{\frac32}}A_0\\
&+\frac{3\pi}{8}u\Bigl(\frac8{q^{\frac32}}-\frac1{1+\sqrt q}\Bigr)
+\frac{3(1-6u^2+u^4)}{4q^{\frac32}}\frac{\arctan u}{u}
+\frac{3(1-6u^2+u^4)(3+u^2)}{4q^{\frac72}}.
\end{aligned}
\]
For \(0<u\le\frac16\), we use
\[
\begin{gathered}
q^{\frac32}\le1+2u^2,\qquad
\ln q\ge u^2-\frac{u^4}{2},\qquad
\frac1q\ge1-u^2,\\
q^{-\frac32}\ge1-\frac32u^2\ge1-2u^2,\qquad
q^{-\frac72}\ge1-\frac72u^2\ge1-4u^2,
\end{gathered}
\]
together with \(\arctan u\ge u-\frac{u^3}{3}\) and
\(\ln6>1\). The five terms on the right-hand side are estimated as
\[
\begin{gathered}
z_0\Bigl(-\frac52+\frac{3(1-u^2)}{q^{\frac32}}\Bigr)\ge\frac12-9u^2,\\
-\frac{3(1-u^2)}{q^{\frac32}}A_0\ge-6+\frac{59}{4}u^2,\\
\frac{3\pi}{8}u\Bigl(\frac8{q^{\frac32}}-\frac1{1+\sqrt q}\Bigr)\ge7u,\\
\frac{3(1-6u^2+u^4)}{4q^{\frac32}}\frac{\arctan u}{u}\ge\frac34-\frac{25}{4}u^2,\\
\frac{3(1-6u^2+u^4)(3+u^2)}{4q^{\frac72}}\ge\frac94-\frac{45}{2}u^2.
\end{gathered}
\]
Summing the five bounds gives
\[
\frac{D}{u}>7u-\frac{93}{4}u^2
=u\Bigl(7-\frac{93}{4}u\Bigr)>0.
\]
Therefore \(D>0\).
Therefore \(U_3-V\ge D>0\) for \(t\ge6\).

\emph{(c) Positivity of \(V'\) and completion of the lower bound.}
The estimates above give \(V<\sqrt{1+t^2}/5\) for every \(t>0\). Indeed,
on \([0,\frac1{\sqrt3}]\) one has \(V\le t^2/2\le1/6<1/5\); on
\([\frac1{\sqrt3},\sqrt5]\), the bound \(V\le U_+\) gives
\(5V<\sqrt{1+t^2}\) because
\(20w^2-25w+8>0\) has discriminant \(-15\); on \([\sqrt5,6]\) the bound
\(V\le U_2\) gives \(5V<5U_2=\frac34+\frac35t<\sqrt{1+t^2}\); and for
\(t\ge6\), \(V\le U_3\le\Lambda<\sqrt{37}/5\). Therefore
\[
(t^2V')'=3t^2(1+t^2)^{-2}\bigl(\sqrt{1+t^2}-5V\bigr)>0,
\]
so \(V'>0\) on \((0,\infty)\). In particular \(V\ge V(2)>\frac7{20}\)
for \(t\ge2\), which completes the lower bound \(V_-\le V\). Together
with the upper bounds already proved, and with \(V\le\min\{U_2,U_3\}\)
on \([6,\infty)\), this proves \(V_-\le V\le V_+\).
\end{proof}

\begin{lemma}\label{lem:sharp}
For \(\frac1{\sqrt3}\le t\le\sqrt5\), put \(q:=1-w(t)^2\) and
\[
V_-^\sharp(t):=\frac q2-\frac{q^2}{10}.
\]
Then \(V(t)\ge V_-^\sharp(t)\).
\end{lemma}

\begin{proof}
Let \(U:=V_-^\sharp\). Substituting \(U\) gives
\[
\mathcal L U-R_0
=-\frac{q(1-q)(1-w)^2}{w}\,\mathcal Q(w),
\]
where \(\mathcal Q\) is a cubic with \(\mathcal Q(0)=3\),
\(\mathcal Q(1)=\frac9{10}\), and a single interior maximum on
\([0,1]\); hence \(\mathcal Q>0\) there and
\(\mathcal L U\le R_0\) for \(0<w\le1\).

Substitution of the power series into \eqref{eq:Vode} shows that
\[
V(t)-U(t)=\frac3{560}t^6+O(t^8)\qquad(t\to0^+).
\]
Also \(U(1)=\frac9{40}\), \(U'(1)=\frac15\). The explicit formulas for
\(V(1)\) and \(V'(1)\) yield
\[
V(1)>\frac9{40},\qquad V'(1)>\frac15.
\]
Thus \(y:=V-U\) satisfies \(y>0\) on \((0,1)\) by the Sturm
comparison argument used in Proposition~\ref{prop:Vprops}(iv), and
\(y(1)>0\), \(y'(1)>0\).

On \([1,\sqrt5]\) we have \(T_0>0\). Moreover
\(T_0(1)=2\sqrt2>0\), \(T_0'(1)=-\sqrt2<0\), so
\(F(1):=T_0(1)y'(1)-y(1)T_0'(1)>0\). Since
\[
\bigl(t^2(T_0y'-yT_0')\bigr)'=T_0(R_0-\mathcal L U)\ge0,
\]
the ratio \(y/T_0\) is increasing on \([1,\sqrt5]\); hence \(y>0\) there.
Therefore \(V\ge V_-^\sharp\) on \([1/\sqrt3,\sqrt5]\).
\end{proof}

\section{Non-existence at the endpoint}\label{sec:endpoint}

In this section we prove Theorem~\ref{thm:main}. The band \(\beta\ge\frac15\)
is excluded first; on \(0<\beta\le\frac15\) we use the single curve
\(T(\beta)=\beta^{-\frac{1}{2}}\), a master barrier, and a tail-mass comparison.
Subsection~\ref{sec:upper} handles the upper band,
Subsections~\ref{sec:barrier} and~\ref{subsec:A} prepare and verify the
master barrier along this curve, and Subsection~\ref{sec:tail} closes the
argument by the tail-mass comparison.

\subsection{The upper band: exclusion of \texorpdfstring{\(\beta\ge\frac15\)}{beta at least one fifth}}\label{sec:upper}

Let \(Q\) be a positive radial decaying solution of \eqref{eq:Q} with
\(0<\beta\le\beta_*\). Set
\[
X:=\omega_c\beta^2M,\qquad \tau:=\frac{L_6}{X},\qquad
\tau_*:=16\omega_c,\qquad
R_1:=R_1(\beta)=(1+\beta-\omega_c\beta^2)^{-\frac{1}{2}}.
\]
Proposition~\ref{prop:pohozaev} gives
\[
L_4=\frac{4X}{\beta},\qquad L_6=X\tau,\qquad G=X(3+\tau),
\]
and Lemma~\ref{lem:moment} together with Theorem~\ref{thm:globalcomp} gives
\begin{equation}\label{eq:r1-moment}
L_4\le4\Theta R_1^3,\qquad L_6\le\Theta R_1^3,\qquad
L_8\le\frac{\Theta}{2}R_1^3.
\end{equation}

\begin{lemma}\label{lem:feasible}
Every solution satisfies
\begin{equation}\label{eq:r1-feasible}
\tau\ge\tau_*,\qquad X_S(\tau)\le X\le X_U(\tau;\beta),
\end{equation}
where
\[
X_S(\tau):=\frac{\Theta\sqrt\tau}{(\tau+3)^{\frac{3}{2}}},\qquad
X_U(\tau;\beta):=\min\Bigl\{\frac{\Theta R_1^3}{\tau},
\frac{2\Theta R_1^3}{\beta\tau^2},\ \beta\Theta R_1^3\Bigr\}.
\]
\end{lemma}

\begin{proof}
H\"older's inequality \(L_4^2\le ML_6\) gives
\(\frac{16X^2}{\beta^2}\le \frac{X^2\tau}{\omega_c\beta^2}\), hence
\(\tau\ge16\omega_c=\tau_*\). The sharp Sobolev inequality \eqref{eq:sobolev}
gives \(X\tau\le \frac{X^3(3+\tau)^3}{\Theta^2}\), that is
\(X\ge X_S(\tau)\). The first and third bounds in \(X_U\) follow from
\eqref{eq:r1-moment}. Finally \(L_6^2\le L_4L_8\) and
\eqref{eq:r1-moment} give \(X^2\tau^2\le\frac{2X\Theta R_1^3}{\beta}\), hence
\(X\le\frac{2\Theta R_1^3}{\beta\tau^2}\).
\end{proof}

Apply the sharp Nash inequality \eqref{eq:nash} to \(f=Q^2\). Since
\(\nabla(Q^2)=2Q\nabla Q\), integration by parts using \eqref{eq:Q} gives
\[
\int|\nabla(Q^2)|^2
=\frac43\bigl(\beta L_6+L_8-\omega_c\beta^2L_4\bigr).
\]
Put
\[
B_0:=\frac{3\cdot4^{\frac{2}{3}}\omega_c^{\frac{4}{3}}}{C_3},\qquad
N_+(\tau,X;\beta):=\beta(\tau-4\omega_c)X^{\frac{2}{3}}
+\frac{\Theta}{2}R_1^3X^{-\frac{1}{3}}.
\]
The same computation as in the Nash inequality yields
\begin{equation}\label{eq:r1-nash}
N_+(\tau,X;\beta)\ge B_0\beta.
\end{equation}

Define
\[
g_0(\tau):=\frac{\tau^{\frac{5}{2}}}{(\tau+3)^{\frac{3}{2}}},\qquad
\mathcal A:=\frac{\Theta^{\frac{2}{3}}}{B_0}
=\frac{32\cdot5^{\frac53}}{6^{\frac53}z^2\pi^2}.
\]
Let \(z\) be the first positive root of \(\tan z=z\). We use \(z>2\sqrt5\)
and the equivalent inequality
\(\bigl(\frac56\bigr)^5<\bigl(\frac34\bigr)^3\). Hence
\[
\mathcal A
=\frac{32\cdot5^{\frac53}}{6^{\frac53}z^2\pi^2}
<\frac{24}{z^2\pi^2}
<\frac{6}{5\pi^2}<\frac18,
\qquad
\tau_*=\frac{3\pi^2}{4}>7.
\]

\begin{lemma}\label{lem:monotone}
Assume \(\frac15\le\beta\le\beta_*\) and \((\tau,X)\) satisfies
\eqref{eq:r1-feasible} and \eqref{eq:r1-nash}. Then \(\tau\le12\) and
\begin{equation}\label{eq:r1-N-bound}
N_+(\tau,X;\beta)<B_0\beta.
\end{equation}
\end{lemma}

\begin{proof}
On \([0,\beta_*]\), \(R_1^{-2}=1+\beta-\omega_c\beta^2\) is increasing;
hence for \(\beta\ge\frac15\),
\(R_1^3<\frac{4}{5}\). Consequently \(\frac{R_1^3}{\beta}<4\) and
\(\frac{2R_1^3}{\beta}<8\).

If \(\tau>12\), then \(\beta\tau>2\) and \(\beta^2\tau^2>2\). Therefore
the second expression in \(X_U\) is smaller than the first, and the third
is larger than the second, so
\(X_U=\frac{2\Theta R_1^3}{\beta\tau^2}\). From \(X_S\le X_U\) we get
\[
g_0(\tau)\le\frac{2R_1^3}{\beta}.
\]
But \(g_0\) is strictly increasing and
\[
g_0(12)=\frac{12^{\frac{5}{2}}}{15^{\frac{3}{2}}}>8,
\qquad
\frac{2R_1^3}{\beta}<8,
\]
a contradiction. Thus \(\tau\le12\).

For fixed \(\tau\), \(X\mapsto N_+(\tau,X;\beta)\) has derivative
\[
\partial_XN_+=\frac13X^{-\frac{4}{3}}\Bigl(2\beta(\tau-4\omega_c)X-\frac{\Theta}{2}R_1^3\Bigr),
\]
so its maximum over \([X_S,X_U]\) is attained at an endpoint. At
\(X=X_S(\tau)\),
\[
\frac{N_+(\tau,X_S(\tau);\beta)}{B_0\beta}
=\mathcal A\left[
\frac{(\tau-4\omega_c)\tau^{\frac{1}{3}}}{\tau+3}
+\frac{R_1^3}{2\beta}\tau^{-\frac{1}{6}}\sqrt{\tau+3}\right].
\]
The bracket is increasing in \(\tau\) on \([\tau_*,12]\), and the factor
\(\frac{R_1^3}{2\beta}<2\). Hence
\[
\frac{N_+(\tau,X_S(\tau);\beta)}{B_0\beta}
<\mathcal A\left(
\frac{4\cdot12^{\frac13}}{5}+2\cdot12^{-\frac{1}{6}}\sqrt{15}\right).
\]
The right-hand side is less than \(1\).

At the endpoint \(X=X_U\), if \(\tau\le\frac{2}{\beta}\), then
\(X_U=\Theta \frac{R_1^3}{\tau}\); monotonicity in \(\tau\) and \(\beta\) reduces
the bound to the value at \(\tau=\frac{2}{\beta}\), where this branch meets the
second one. If \(\tau\ge\frac{2}{\beta}\), then
\(X_U=\frac{2\Theta R_1^3}{\beta\tau^2}\) and
\[
\frac{N_+(\tau,X_U;\beta)}{B_0\beta}
=\mathcal A\Bigl(\frac{2R_1^3}{\beta}\Bigr)^{\frac{2}{3}}
\left[(\tau-4\omega_c)\tau^{-\frac{4}{3}}+\frac14\tau^{\frac{2}{3}}\right].
\]
The bracket increases with \(\tau\), so its maximum occurs at \(\tau=12\),
\(\beta=\frac15\). Since \((\frac{2R_1^3}{\beta})^{\frac{2}{3}}<4\),
\[
\frac{N_+(\tau,X_U;\beta)}{B_0\beta}
<\frac12\Bigl(\frac25+\frac{25}{16}\Bigr)<1,
\]
since \(\frac{25}{16}<\frac85\). Hence the displayed quotient is below \(1\).
Thus \(N_+<B_0\beta\) in both cases, contradicting \eqref{eq:r1-nash}.
\end{proof}

\begin{theorem}\label{thm:upper}
If \(Q\) is a positive radial decaying solution of \eqref{eq:Q} with
\(0<\beta\le\beta_*\), then \(0<\beta<\frac15\).
\end{theorem}

\begin{proof}
If \(\beta\ge\frac15\), Lemmas~\ref{lem:feasible} and~\ref{lem:monotone}
together with \eqref{eq:r1-nash} give a contradiction.
\end{proof}

\subsection{Envelopes and structural estimates}\label{sec:barrier}

For \(u=u(t)\) put
\[
\mathcal R(u):=-\frac13\Bigl(u''+\frac2t u'\Bigr)
+\omega_c\beta^2u-\beta u^3-u^5.
\]
Writing \(Q(\sqrt3t)=\Phi+h\), the expansion in powers of \(g\) gives
\(N_E^-\le\bar N_\Phi\le N_E^+\), where
\(\bar N_\Phi=\frac{\mathcal R(\Phi)}{\beta^2}\) and \(N_E^\pm\) are
the expressions in \eqref{eq:NE}--\eqref{eq:NEm}. Here \(V_\pm\) are
the envelopes \eqref{eq:Vhat}--\eqref{eq:U3}.

\begin{lemma}\label{lem:residual}
On \(\mathcal D\) one has \(N_E^-\le\bar N_\Phi\le N_E^+\).
\end{lemma}

\begin{proof}
The identity
\[
\mathcal R(\varphi+\delta)
=\mathcal R(\varphi)-L(\delta)
-(3\beta\varphi+10\varphi^3)\delta^2
-(10\varphi^2+\beta)\delta^3-5\varphi\delta^4-\delta^5
\]
where
\[
L(\delta):=\frac13\Bigl(\delta''+\frac2t\delta'\Bigr)
-\omega_c\beta^2\delta+3\beta\varphi^2\delta+5\varphi^4\delta.
\]
Here \(\delta=\beta^2g\). Substituting \(\varphi=w-\beta V\), using
\(A_*(wV)=\omega_c+3wV-10(wV)^2\), the concavity of \(A_*\) and the
definition of \(A_{\mathrm{lo}}\), and the monotonicity of \(f'\), and
replacing \(V\) by \(V_-\) or \(V_+\) term by term, together
with \(V_-\le V\le V_+\) and
\(0\le x_+<\frac{1}{5}\) (proved below as part of (E2)), gives
\eqref{eq:NE}--\eqref{eq:NEm}; at \(\beta=0\),
\(N_E^+(t,0)=A_{\max}w-g_{\mathrm{der}}-5w^4g\).
\end{proof}

We shall use the following elementary structural bounds.

\begin{lemma}\label{lem:struct}
On \(\mathcal D\),
\begin{enumerate}[label=(E\arabic*)]
\item \(g(t)\le\frac{57}{100}V_-(t)\) for \(t\le\sqrt7\), and
\(g(t)\le\frac9{14}V_-(t)\) for all \(t\);
\item \(0\le x_+(t)<\frac{49}{250}\);
\item \(\beta V_+(t)\le\frac25w(t)\) and \(\beta x_+\le\frac25w^2\);
\item \(\beta V_+(t)^3\le \frac1{12}V_-(t)\).
\end{enumerate}
\end{lemma}

\begin{proof}
For (E1), on \(0\le t\le\frac1{\sqrt3}\) one has
\(g/V_-=\frac{11}{20}<\frac{57}{100}\). On
\(\frac1{\sqrt3}\le t\le\sqrt5\), \(V_-=\frac{11-10w}{20}\), and
\[
g\le\frac{57}{100}V_-
\Longleftrightarrow
440w^2-570w+187\ge0.
\]
The discriminant is negative. On
\(\sqrt5\le t\le\sqrt7\), \(V_-=\frac7{20}\) and
\[
\frac{g}{V_-}\le\frac{22}{35}\frac{t^2}{1+t^2}
\le\frac{22}{35}\cdot\frac78=\frac{11}{20}<\frac{57}{100}.
\]
For \(t\ge\sqrt7\), the same formula gives \(g/V_-\le22/35<9/14\),
which also holds for \(t\le\sqrt7\).

For (E2), on each of the intervals
\([0,\frac1{\sqrt3}]\), \([\frac1{\sqrt3},\sqrt5]\),
\([\sqrt5,6]\), and \([6,\infty)\), the displayed formula for \(V_+\) and
elementary differentiation or monotonicity yields \(x_+<\frac{49}{250}\).

For (E3), if \(t\le\sqrt5\), then \(\beta\le\frac15\), \(V_+<\frac12\),
and \(w\ge\frac1{\sqrt6}>\frac13\), so
\(\beta V_+<\frac25w\). If \(t\ge\sqrt5\), then
\[
\beta V_+\le\frac{15+12t}{100t^2}<\frac1{5t}
\le\frac25w,
\]
because \(15<8t\) and \(4t^2>1+t^2\). The bound for \(\beta x_+\)
follows by multiplying by \(w\le1\).

For (E4), on \(0\le t\le\frac1{\sqrt3}\),
\[
\frac{\beta V_+^3}{V_-}
\le\frac15\Bigl(\frac{t^2}{2}\Bigr)^3\frac{5(1+t^2)}{2t^2}
=\frac{t^4(1+t^2)}{16}\le\frac1{108}<\frac1{12}.
\]
On \(\frac1{\sqrt3}\le t\le\sqrt5\), put
\(a:=\frac58-\frac w2\in(\frac9{50},\frac{43}{100})\). It suffices
to prove
\[
\frac{12}{5}a^3-a+\frac3{40}\le0.
\]
The derivative \(36a^2/5-1\) vanishes at \(a=\frac{\sqrt5}{6}<\frac12\),
so the maximum on this interval is at an endpoint; both endpoint values
are negative. If \(\sqrt5\le t\le6\), take the worst case
\(\beta=t^{-2}\) and \(V_+\le U_2\). The derivative of
\((a+bt)^3/t^2\), with \(a=\frac3{20}\) and \(b=\frac3{25}\),
has the sign of \(bt-2a\), so its maximum occurs at an endpoint. At
\(t=\sqrt5\), \(\beta=\frac15\) and \(V_+\le\frac{21}{50}<\frac12\);
at \(t=6\), \(\beta=\frac1{36}\) and \(V_+<\frac9{10}\). In both cases
\(\beta V_+^3<\frac7{240}=\frac1{12}V_-\).
Finally, for \(t\ge6\), use \(V_+\le U_3\). Since
\(U_3'=\frac{5(\ln t-2)}{2t^2}\), its maximum on \([6,9]\) occurs at an
endpoint. At the two endpoints,
\[
U_3(6)=\frac{3\pi}{8}-\frac{5(\ln6-1)}{12}<\frac9{10},\qquad
U_3(9)=\frac{3\pi}{8}-\frac{5(\ln9-1)}{18}<\frac9{10}.
\]
Hence \(\beta V_+^3<\frac7{240}\). For \(t\ge9\), \(V_+\le U_3\le\Lambda<\frac65\)
and \(\beta\le\frac1{81}\), again giving
\(\beta V_+^3<\frac7{240}\). This proves (E4).
\end{proof}

\begin{lemma}\label{lem:lemma3a}
For \((t,\beta)\in\mathcal D\),
\[
\partial_\beta N_E^+(t,\beta)<0,\qquad
\partial_\beta N_E^-(t,\beta)<0,\qquad
\partial_\beta M_1(t,\beta)>0.
\]
Consequently \(M_1(t,\beta)>0\) and \(N_E^+(t,\beta)\le N_E^+(t,0)\).
\end{lemma}

\begin{proof}
For the plus sign put \(\varphi=\varphi_-\), \(\widehat V=V_+\), \(\mu=V_-\),
\(x=x_+\); for the minus sign put \(\varphi=\varphi_+\), \(\widehat V=V_-\),
\(\mu=V_+\). Put \(A_+:=A_{\max}\) and \(A_-:=A_{\mathrm{lo}}\). In both
cases \(\varphi=w-\beta \widehat V\), and differentiating yields
\[
\partial_\beta N_E^\pm=-A_\pm \mu+\Pi_0+\Pi_1+T_2+T_3+T_4+T_5,
\]
where, with \(q:=\beta \widehat V\),
\[
\Pi_0=2\beta \widehat V^3+3\beta^2\widehat V^5\quad(\text{or }2\beta V_-^3(1-5x_+)+3\beta^2V_-^5
\text{ for the minus sign}),
\]
\[
\Pi_1=\bigl(-3\varphi^2+20\varphi^3\widehat V+2\beta(3\varphi \widehat V+\omega_c)\bigr)g,
\]
\[
T_2=-g^2\bigl[9\beta^2\varphi+20\beta\varphi^3-3\beta^3\widehat V
-30\beta^2\varphi^2\widehat V\bigr],
\]
\[
T_3=-g^3\bigl[40\beta^3\varphi^2+5\beta^4
-20\beta^4\varphi \widehat V\bigr],\qquad
T_4=-5\beta^5g^4(6\varphi-\beta \widehat V),\qquad
T_5=-8\beta^7g^5.
\]
By (E3), \(q\le\frac{2w}{5}\le2\frac{\varphi+q}{5}\), so \(q\le\frac{2\varphi}{3}\). Hence
\[
\begin{aligned}
9\beta\varphi+20\varphi^3-30q\varphi^2-3\beta q
&=\varphi(9\beta+20\varphi^2-30q\varphi)-3\beta q\\
&\ge 9\beta\varphi-3\beta q\ge0,
\end{aligned}
\]
which proves \(T_2\le0\). Also, using \(q\le\frac{2\varphi}{3}\),
\[
40\varphi^2+5\beta-20\varphi q
\ge\frac{80}{3}\varphi^2+5\beta>0,
\]
so \(T_3\le0\), while \(6\varphi-q>0\) gives \(T_4\le0\); clearly
\(T_5\le0\).

Next, since \(x_+<\frac{1}{5}\), \(q\widehat V<\frac{2}{25}\), and
\[
\Pi_0\le\Bigl(2+\frac{6}{25}\Bigr)\beta \widehat V^3
=\frac{56}{25}\beta \widehat V^3.
\]
By (E4), \(\beta \widehat V^3\le \frac{\mu}{12}\) in both cases, so
\(\Pi_0\le\frac{14\mu}{75}<\frac{\mu}{5}\).

We split according to whether \(\varphi \widehat V\le\frac{3}{20}\).

\emph{Case 1: \(\varphi \widehat V\le\frac{3}{20}\).} Then
\(\varphi^2(20\varphi \widehat V-3)\le0\), while \(6\varphi \widehat V\le\frac{9}{10}\) and
\(\omega_c<\frac7{15}\). Since
\(\beta\le\frac{1}{5}\),
\[
\Pi_1\le\beta\Bigl(6\varphi \widehat V+2\omega_c\Bigr)g<\frac38g
\le\frac14\mu.
\]
Therefore
\[
\partial_\beta N_E^\pm<-A_\pm \mu+
\Bigl(\frac15+\frac14\Bigr)\mu
=-A_\pm \mu+\frac{9}{20}\mu<0.
\]
Here \(A_\pm\ge\omega_c>\frac{9}{20}\); hence the last expression is
negative.

\emph{Case 2: \(\varphi \widehat V>\frac{3}{20}\).} We first record two bounds
valid on \(\mathcal D\):
\begin{equation}\label{eq:betaratio}
\beta V_+^2<\frac1{24},\qquad \beta V_+^3<\frac1{17}V_-.
\end{equation}
For the first, on \(t\le\frac1{\sqrt3}\) one has \(\beta V_+^2\le\frac1{180}\);
on \([\frac1{\sqrt3},\sqrt5]\) one has \(V_+\le\frac{17}{40}\); on
\([\sqrt5,6]\) one has \(U_2(t)/t\le\frac{39}{200}\); and on
\([6,\infty)\) one uses \(U_3<\frac9{10}\) on \([6,9]\) and
\(U_3\le\Lambda<\frac{59}{50}\), \(\beta\le\frac1{81}\) on \([9,\infty)\).
The second follows similarly: on \(t\le\frac1{\sqrt3}\) it is the first estimate
in the proof of (E4); on \([\frac1{\sqrt3},\sqrt5]\) it suffices to check
\(a^3\le\frac29(a-\frac3{40})\) for \(a=\frac58-\frac w2\in
(\frac9{50},\frac{17}{40})\); on \([\sqrt5,6]\) the function
\((15+12t)^3/t^2\) has its maximum at an endpoint and both endpoint
values are less than \(\frac1{17}\cdot\frac7{20}\); and on
\((6,9]\) one uses \(U_3<\frac9{10}\), while on \([9,\infty)\) one
uses \(U_3\le\Lambda<\frac{59}{50}\) and \(\beta\le\frac1{81}\).
Thus \eqref{eq:betaratio} holds.

In Case 2 we have \(t>\frac1{\sqrt3}\), since the definition of \(x_+\)
gives \(x_+<\frac3{20}\) on \(t\le\frac1{\sqrt3}\). We claim
\[
\varphi^2(20\varphi \widehat V-3)g\le\frac3{10}\mu.
\]
If \(20\varphi \widehat V-3\le0\), this is immediate. Otherwise
\(\varphi \widehat V\le x_+<\frac{49}{250}\) and \(\varphi\le w\), so the left side is at
most \(w^2(20x_+-3)g\). Since \(V_-\le\mu\) in both cases, it suffices to
prove
\[
w^2g(20x_+-3)\le\frac3{10}V_-.
\]
For \(t\ge\sqrt5\), \(x_+<\frac{49}{250}\) gives \(20x_+-3<1\), while
\(w^2g/V_-<49/500\); hence the product is less than \(3/10\).
For \(\frac1{\sqrt3}\le t<\sqrt5\), put \(B:=20x_+-3=\frac{25}{2}w-10w^2-3\).
Completing the square gives \(B=\frac{29}{32}-10(w-\frac58)^2\).
If \(w\le\frac34\), then \(B\le\frac{29}{32}\),
\(w^2(1-w^2)\le\frac14\), and \(V_-=\frac{11-10w}{20}\ge\frac7{40}\);
thus
\[
w^2gB\le\frac{11}{50}\cdot\frac14\cdot\frac{29}{32}
<\frac3{10}\cdot\frac7{40}\le\frac3{10}V_-.
\]
If \(w\ge\frac34\), then, by concavity of \(B\),
\[
B\le B\Bigl(\frac34\Bigr)+B'\Bigl(\frac34\Bigr)
\Bigl(w-\frac34\Bigr)=\frac{21}{8}-\frac52w.
\]
Using again \(w^2(1-w^2)\le\frac14\), we obtain
\[
w^2gB\le\frac{11}{200}\Bigl(\frac{21}{8}-\frac52w\Bigr)
\le\frac{3(11-10w)}{200}=\frac3{10}V_-,
\]
because \(33-20w>0\). This proves the claim.

By \eqref{eq:betaratio},
\[
\Pi_0\le\frac{17}{8}\beta \widehat V^3\le\frac18\mu.
\]
The remaining terms in \(\Pi_1\) satisfy
\[
(6\beta\varphi \widehat V+2\omega_c\beta)g<\frac6{25}\mu.
\]
If \(t\le\sqrt7\), then \(\varphi \widehat V<\frac{49}{250}\),
\(\beta\le\frac15\), and \(\omega_c<\frac{25}{54}\), so the factor
in parentheses is below \(\frac{8}{19}\), while (E1) gives
\(g\le\frac{57}{100}\mu\). If \(t>\sqrt7\), then \(\beta<\frac17\), the
same factor is below \(\frac7{23}\), and \(g\le\frac9{14}\mu\).
Consequently
\[
\partial_\beta N_E^\pm<-A_\pm \mu+
\Bigl(\frac18+\frac{3}{10}+\frac6{25}\Bigr)\mu
<-A_\pm \mu+\frac{133}{200}\mu.
\]
In Case 2 we have \(A_\pm>\frac{133}{200}\). For the plus sign,
\(A_+=\omega_c+\frac{9}{40}>\frac{133}{200}\). For the minus sign,
\(x_->\frac{3}{20}\) and \(x_+<\frac{49}{250}\), and since \(A_*\)
decreases on \([\frac{3}{20},\frac{49}{250}]\), it suffices to check the
endpoint value at \(\frac{49}{250}\), which is greater than
\(\frac{133}{200}\).
Thus \(\partial_\beta N_E^\pm<0\) in both cases.

Finally \(\partial_\beta M_1=3w^2-2\omega_c\beta\). For \(\beta>0\),
\(t\le\beta^{-\frac{1}{2}}\) gives \(w^2\ge\frac{\beta}{1+\beta}\); hence
\(3w^2> \beta>2\omega_c\beta\), since \(\beta\le\frac{1}{5}\) and
\(\omega_c<\frac{1}{2}\). At \(\beta=0\) the derivative equals \(3w^2>0\). This
proves the lemma.
\end{proof}

\subsection{The master barrier and its verification}\label{subsec:A}
\begin{lemma}\label{lem:A}
For every \((t,\beta)\in\mathcal D\),
\[
N_E^+(t,\beta)\le\frac8{25}.
\]
\end{lemma}

\begin{proof}
By Lemma~\ref{lem:lemma3a}, \(N_E^+(t,\beta)\le N_E^+(t,0)\). At \(\beta=0\),
\(\varphi_\pm=w\) and \(g=\frac{11(1-w^2)}{50}\), so
\[
N_E^+(t,0)=N_0(w):=A_{\max}w-\frac{11}{150}w^4(13-7w^2),
\qquad A_{\max}=\omega_c+\frac9{40},
\]
where \(w=(1+t^2)^{-\frac{1}{2}}\in(0,1]\). We prove \(N_0(w)\le\frac{8}{25}\) on \([0,1]\).
Since \(\omega_c<\frac{25}{54}\), we have \(A_{\max}<\frac{86}{125}\).

If \(0\le w\le\frac23\), then \(13-7w^2\ge\frac{89}{9}\), hence
\[
N_0(w)\le\frac{86}{125}w-\frac{11}{150}\cdot\frac{89}{9}w^4.
\]
Weighted AM-GM gives a maximum not exceeding
\(\frac{8}{25}\) on \(0\le w\le\frac23\).

If \(\frac23\le w\le1\), the elementary identity
\[
13-7w^2-\frac{53-35w}{3}
=\frac73(3w-2)(1-w)\ge0
\]
gives \(13-7w^2\ge\frac{53-35w}{3}\). Put
\(P_0(w):=w^4(53-35w)\). A direct difference-of-powers factorization
at \(w=\frac23\) gives
\[
P_0(w)\ge P_0\Bigl(\frac23\Bigr)
+P_0'\Bigl(\frac23\Bigr)\Bigl(w-\frac23\Bigr),
\]
because after extraction of \((w-\frac23)^2\) the remaining factor is
positive on \([\frac23,1]\). Hence
\[
N_0(w)\le A_{\max}w-\frac{11}{450}P_0(w)
\]
on \([\frac23,1]\), and the right-hand side is decreasing there; at
\(w=\frac23\) it is less than \(\frac{8}{25}\). Thus
\(N_E^+(t,\beta)\le N_0(w)\le\frac{8}{25}\).
\end{proof}

For \((t,\beta)\in\mathcal D\) put
\[
G(t,\beta):=25N_E^-(t,\beta)-4M_1(t,\beta)t^2,
\]
\[
q_+(t,\beta):=\min\Bigl\{w(t),\ w(t)-\beta V_-(t)+\beta^2g(t)
+\frac4{25}\beta^2t^2\Bigr\},
\]
and
\[
M_2(t,\beta):=3\beta q_+(t,\beta)^2+5q_+(t,\beta)^4-\omega_c\beta^2.
\]
It suffices to prove
\(25N_E^-(t,\beta)\ge4M_2(t,\beta)t^2\) for \(0<\beta\le\beta_0(t)\).
Below \(V_\pm\) always denote the envelopes \eqref{eq:Vhat}--\eqref{eq:U3}.
The derivation
of \eqref{eq:NEm} uses only \(V_-\le V\le V_+\), \(0<x_+<\frac{1}{5}\),
the concavity of \(A_*\) and the definition of \(A_{\mathrm{lo}}\), and
the monotonicity of \(f'\), so that inequality holds
throughout the ranges below. Note also that \(M_2\le M_1\), since
\(q_+\le w\).

\begin{lemma}\label{lem:M2mono}
For \(\frac1{\sqrt3}\le t<\sqrt5\) and \(0\le\beta\le\frac15\),
\[
M_2(t,\beta)\le M_2(t,\frac15).
\]
\end{lemma}

\begin{proof}
Put \(x=w^2\) and
\[
\mathcal B:=g+\frac4{25}t^2=\frac{(1-x)(11x+8)}{50x}.
\]
Here \(V_-=\frac{11}{20}-\frac w2\), and
\(w\in[\frac1{\sqrt6},\frac{\sqrt3}{2}]\subset[\frac25,\frac78]\).
Both \(V_-\) and \(\mathcal B\) decrease with \(w\), and one checks that
\(V_-\ge\mathcal B/5\); hence \(q_+=w-\delta\) with
\(\delta:=\beta V_--\beta^2\mathcal B\in[0,\beta V_-]\).

We claim \(\delta\le\frac1{20}\). If \(w\le\frac12\), then
\(V_-\le\frac7{20}\) and \(\mathcal B>\frac35\), so
\(\delta\le\frac7{20}\beta-\frac35\beta^2<\frac1{20}\)
(the maximum over \(0\le\beta\le\frac15\) occurs at \(\beta=\frac15\)).
If \(\frac12\le w\le\frac23\), then \(V_-\le\frac3{10}\) and
\(\mathcal B>\frac3{10}\), so
\(\delta\le\frac3{10}\beta-\frac3{10}\beta^2<\frac1{20}\).
If \(w\ge\frac23\), then \(V_-\le\frac{13}{60}\), so
\(\delta\le\frac{13}{60}\cdot\frac15<\frac1{20}\). Thus
\[
q_+\ge w-\frac1{20}\ge\frac67w>0.
\]
Also \(\mathcal B w^3\ge\frac8{125}\): indeed
\(50\mathcal B w^3=w(1-w^2)(11w^2+8)\); its derivative changes sign
once on \([\frac25,\frac78]\), from positive to negative, while its
values at \(\frac25\) and \(\frac78\) both exceed \(\frac{16}{5}\).

Write \(q:=q_+(t,\beta)\). Since \(q'=-V_-+2\beta\mathcal B\) and
\(q''=2\mathcal B\), differentiating twice gives
\[
M_2''=12qq'+(6\beta+60q^2)q'^2+12\beta\mathcal B q
+40\mathcal B q^3-2\omega_c.
\]
Put \(A:=6\beta+60q^2\). Completing the square gives
\[
Aq'^2+12qq'\ge-\frac{36q^2}{A}
=-\frac{6q^2}{\beta+10q^2}\ge-\frac35.
\]
Moreover,
\[
40\mathcal B q^3\ge40\Bigl(\frac67\Bigr)^3\mathcal B w^3
>40\Bigl(\frac67\Bigr)^3\frac8{125}>\frac85.
\]
Since \(2\omega_c<1\), we obtain
\[
M_2''>-\frac35+\frac85-1=0.
\]
Thus \(M_2\) is strictly convex in \(\beta\).

Next we prove \(M_2(t,\frac15)\ge M_2(t,0)=5w^4\). At \(\beta=0\),
\[
M_2'(t,0)=w^2(2w-1)(5w-3).
\]
This is nonnegative when \(w\le\frac12\) or \(w\ge\frac35\); convexity
then yields
\(M_2(t,\frac15)\ge M_2(t,0)+\frac15M_2'(t,0)\ge M_2(t,0)\).
For \(\frac12<w<\frac35\), put
\(d:=V_-/5-\mathcal B/25\) and \(c:=\frac1{25}\). If
\(\frac12\le w\le\frac{11}{20}\), then \(V_-\le\frac3{10}\) and
\(\mathcal B\ge\mathcal B(\frac{11}{20})>\frac12\); if
\(\frac{11}{20}\le w<\frac35\), then \(V_-\le\frac{11}{40}\) and
\(\mathcal B\ge\mathcal B(\frac35)>\frac25\). Since
\(V_-\ge\frac14\) and \(\mathcal B<1\), one has \(d>0\), while the
displayed estimates give \(d\le c\); therefore
\(q_+(t,\frac15)=w-d\ge w-c\). Thus
\[
\begin{aligned}
M_2(t,\frac15)-M_2(t,0)
&=\frac35q_+^2+5(q_+^4-w^4)-\frac{\omega_c}{25}\\
&\ge\frac35(w-c)^2-5\bigl(w^4-(w-c)^4\bigr)-\frac1{50}
=:G(w).
\end{aligned}
\]
Now
\[
G'(w)=\frac65(w-c)-20\bigl(w^3-(w-c)^3\bigr)<0
\]
on \([\frac12,\frac35]\): indeed,
\(20(w^3-(w-c)^3)-\frac65(w-c)\) is increasing there (its derivative
is \(120cw-60c^2-\frac65>0\)) and positive at \(w=\frac12\). At
\(w=\frac35\) one has \(G(\frac35)>0\); hence \(G(w)>0\). Therefore
\(M_2(t,\frac15)\ge M_2(t,0)\) also in this remaining range.

Since \(M_2\) is convex, it lies below the chord joining the endpoint
values at \(0\) and \(\frac15\); the endpoint inequality just proved
therefore gives \(M_2(t,\beta)\le M_2(t,\frac15)\).
\end{proof}

\begin{lemma}\label{lem:B}
For every \(t>0\) and \(0<\beta\le\beta_0(t)\),
\[
25N_E^-(t,\beta)\ge4M_2(t,\beta)t^2.
\]
\end{lemma}

\begin{proof}
We use the three principal ranges
\[
0<t<\frac1{\sqrt3},\qquad
\frac1{\sqrt3}\le t<\sqrt5,\qquad t\ge\sqrt5,
\]
each of which is verified on a single interval.

\emph{Range 1: \(0<t<\frac{1}{\sqrt{3}}\).} Put \(s=w^2\in[\frac{3}{4},1]\),
\(q=1-s\). Here \(\beta=\frac{1}{5}\), \(g=\frac{11q}{50}\), \(g_{\mathrm{der}}=
11(4s-1)\frac{s^{2}}{75}\), \(V_-=\frac{2q}{5}\), \(V_+=\frac{q}{2s}\). We have
\(\varphi_-\ge w-\frac{2q}{15}\), \(x_-\le\frac{1}{10}\), and hence
\[
A_{\mathrm{lo}}\ge\omega_c+\frac45qw,\qquad
f'(\varphi_+)g\le\Bigl(\frac35s+5s^2\Bigr)\frac{11q}{50}.
\]
Let \(R_2,\dots,R_5\) denote the four higher-order negative terms in
\(N_E^-(t,\frac{1}{5})\) without their minus signs. They satisfy
\(R_2+\cdots+R_5\le \frac{q^{2}}{40}\). Dropping
the positive \(V_-\)-terms gives
\[
N_E^-(t,\frac{1}{5})\ge B(w):=
\Bigl(w-\frac{2q}{15}\Bigr)\Bigl(\omega_c+\frac45qw\Bigr)
-\Bigl[\frac{11(4s-1)s^2}{75}
+\Bigl(\frac35s+5s^2\Bigr)\frac{11q}{50}+\frac{q^2}{40}\Bigr].
\]
Thus \(G(t,\frac{1}{5})\ge s^{-1}P(w)\), where
\[
P(w):=25sB(w)-4M_1(w,\frac{1}{5})q.
\]
Here \(q=1-s\in[0,\frac14]\). We use only elementary factor bounds. First,
\[
w=\sqrt{1-q}\ge1-\frac q2-\frac{q^2}{4}\ge1-\frac{9q}{16}.
\]
Thus
\[
A:=\omega_c+\frac45qw
\ge\frac6{13}+\frac45q\Bigl(1-\frac{9q}{16}\Bigr).
\]
The function \(R:=w-\frac{2q}{15}\) is concave, and its chord between
\(0\) and \(\frac14\) yields
\[
R\ge1-\Bigl(\frac{62}{15}-2\sqrt3\Bigr)q.
\]
For the derivative term,
\[
\frac{11}{75}(3-4q)(1-q)^2
\le\frac{11}{25}-\frac75q+\frac65q^2,
\]
because the difference is
\[
\frac1{75}q(1-4q)(5-11q)\ge0.
\]
Finally,
\[
\Bigl(\frac35(1-q)+5(1-q)^2\Bigr)\frac{11q}{50}
\le\frac{154}{125}q-2q^2,
\]
as follows by replacing the quadratic factor by its upper endpoint on
\([0,\frac14]\). Consequently,
\[
\begin{aligned}
B(w)\ge{}&
\Bigl(1-\Bigl(\frac{62}{15}-2\sqrt3\Bigr)q\Bigr)
\Bigl(\frac6{13}+\frac45q\Bigl(1-\frac{9q}{16}\Bigr)\Bigr)\\
&-\Bigl(\frac{11}{25}-\frac75q+\frac65q^2\Bigr)
-\Bigl(\frac{154}{125}q-2q^2\Bigr)-\frac{q^2}{40}.
\end{aligned}
\]
Since \(M_1(w,\frac15)\le\frac35(1-q)+5(1-q)^2-\frac1{56}\),
the right-hand side of \(P=25(1-q)B-4M_1q\) is a one-variable
expression on \(0\le q\le\frac14\). Its derivative shows that it
decreases and then increases, and at the endpoints and
at its unique interior minimum it is positive; for instance the
minimum exceeds \(\frac1{200}\). Therefore \(P(w)>0\), and by
Lemma~\ref{lem:lemma3a}, \(\partial_\beta G(t,\beta)<0\) gives
\(G(t,\beta)\ge G(t,\frac{1}{5})>0\). Since \(M_2\le M_1\), this
proves \(25N_E^-(t,\beta)\ge4M_2(t,\beta)t^2\) for all
\(0<\beta\le\frac15\).

\emph{Range 2: \(\frac{1}{\sqrt{3}}\le t<\sqrt5\).} Here \(\beta_0(t)=\frac15\), and
\(V_-=\frac{11}{20}-\frac w2\), \(V_+=\frac58-\frac w2\). Put
\[
x:=w^2\in\Bigl[\frac16,\frac34\Bigr],\qquad q:=1-x.
\]
By Lemma~\ref{lem:sharp}, \(V\ge V_-^\sharp\). Since
\[
V_-^\sharp=q\Bigl(\frac25+\frac x{10}\Bigr),
\]
one has
\[
wV\ge wV_-^\sharp
=w(1-w^2)\Bigl(\frac25+\frac{w^2}{10}\Bigr)>\frac{41}{400}
\]
(the function of \(w\) in the middle has its minimum at an endpoint of
\([\frac1{\sqrt6},\frac{\sqrt3}{2}]\)). Together with (E2),
\(wV_+<\frac{49}{250}\), and the concavity of \(A_*\), this yields
\[
A_*\Bigl(\frac{41}{400}\Bigr)>\frac{133}{200},
\qquad
A_*\Bigl(\frac{49}{250}\Bigr)>\frac{133}{200}.
\]
These inequalities follow from \(\omega_c=\frac{3\pi^2}{64}\) and the
definition of \(A_*\).
In the derivation of \eqref{eq:NEm},
\(A_{\mathrm{lo}}\) is only a lower bound for \(A_*(wV)\); here
\(A_*(wV)\ge\frac{133}{200}\), so that derivation may be rerun with
\(\frac{133}{200}\) in place of \(A_{\mathrm{lo}}\).

At \(\beta=\frac15\), put
\[
p:=\varphi_-=\frac{11w}{10}-\frac18,\qquad
g=\frac{11q}{50}.
\]
Let
\(R_2,\dots,R_5\) denote the four negative higher-order terms after
\(f'(\varphi_+)g\) in \eqref{eq:NEm}. On \([\frac16,\frac34]\),
elementary one-variable differentiation gives
\[
w_l:=\frac23+\frac34\Bigl(x-\frac49\Bigr)
-\frac{13}{20}\Bigl(x-\frac49\Bigr)^2\le\sqrt x,
\]
\[
g_{\mathrm{der}}\le g_u:=\frac{19}{625}-\frac{27}{100}x+\frac35x^2,
\qquad
f'(\varphi_+)g\le\frac65x^2(1-x),
\]
and
\[
R_2+R_3+R_4+R_5\le\frac{27}{100}g^2.
\]
We also bound \(q_+\) at \(\beta=\frac15\). With
\[
\delta:=\frac{V_-}{5}-\frac g{25}-\frac{4t^2}{625},
\]
one has \(q_+\le w-\delta\), and simplification gives
\[
\delta-\Bigl(\frac q{50}+\frac1{80}\Bigr)
=\frac{39}{400}-\frac w{10}
-\frac{1-x}{625}\Bigl(18+\frac4x\Bigr)\ge0;
\]
the last expression has a single interior maximum, and its values at the
two endpoints \(w=\frac1{\sqrt6}\) and \(w=\frac{\sqrt3}{2}\) are positive. Put
\[
c:=\frac q{50}+\frac1{80}\le\frac7{240}.
\]
Then \(q_+\le w-\delta\le w\), and with
\(r:=1-\frac{\delta}{w}\in(0,1)\) one has, since \(c\le\frac7{240}\),
\[
r^2\le1-\frac32c,\qquad r^4\le1-3c.
\]
Consequently
\[
M_2(t,\tfrac15)\le\frac35x\Bigl(1-\frac32c\Bigr)
+5x^2(1-3c)-\frac{\omega_c}{25}.
\]
Using \(t^2=\frac qx\ge\frac43q\) and
\(\omega_c>\frac9{20}\), put
\[
\mathcal T:=q\Bigl[\frac35\Bigl(1-\frac32c\Bigr)+5x(1-3c)\Bigr]
-\frac9{500}\cdot\frac{4q}{3}.
\]
Then
\[
\frac4{25}M_2(t,\tfrac15)t^2\le\frac4{25}\mathcal T.
\]
Define
\[
D(x):=\frac{133}{200}\Bigl(\frac{11}{10}w_l-\frac18\Bigr)
-g_u-\frac65x^2(1-x)-\frac{27}{100}g^2-\frac4{25}\mathcal T.
\]
The estimates above give
\[
N_E^-(t,\tfrac15)-\frac4{25}M_2(t,\tfrac15)t^2\ge D(x).
\]
Put \(s:=x-\frac16\in[0,\frac7{12}]\). Expanding the cubic in \(s\)
gives
\[
D\Bigl(\frac16+s\Bigr)=D_0+sQ(s),
\]
where \(D_0>\frac1{600}\) and the quadratic \(Q\) has positive leading
coefficient and negative discriminant, hence is positive on
\(\mathbb R\). Thus
\[
D(x)>D_0>\frac1{600}>0,
\]
and so
\[
25N_E^-(t,\tfrac15)>4M_2(t,\tfrac15)t^2.
\]
For \(0<\beta\le\frac15\), Lemma~\ref{lem:lemma3a} gives
\(N_E^-(t,\beta)\ge N_E^-(t,\frac15)\), while
Lemma~\ref{lem:M2mono} gives \(M_2(t,\beta)\le M_2(t,\frac15)\).
Therefore \(25N_E^-(t,\beta)\ge4M_2(t,\beta)t^2\) on this range.

\emph{Range 3: \(t\ge\sqrt5\).} Put \(u=\frac{1}{t}\in(0,\frac{1}{\sqrt{5}}]\), \(\beta=u^2\).
Then \(V_-=\frac{7}{20}\) and \(V_+\le U_2(t)=\frac{3}{20}+\frac{3}{25u}\). For \(x:=u^2\in(0,\frac{1}{5}]\), the algebraic inequalities
\[
\Bigl(1-\frac x2\Bigr)\Bigl(1+\frac{x^2}{4}\Bigr)
\le\frac1{\sqrt{1+x}}\le1-\frac{2x}{5}
\]
hold. The left follows from \(\sqrt{1+x}\le1+\frac{x}{2}\) and
\[
\Bigl(1+\frac x2\Bigr)\Bigl(1-\frac x2\Bigr)\Bigl(1+\frac{x^2}{4}\Bigr)
=\Bigl(1-\frac{x^2}{4}\Bigr)\Bigl(1+\frac{x^2}{4}\Bigr)
=1-\frac{x^4}{16}<1.
\]
The right is equivalent, after squaring, to
\(x(5-16x+4x^2)\ge0\), which holds for \(x\le\frac{1}{5}\). Since
\(w(t)=\frac{u}{\sqrt{1+u^2}}\) for \(t=\frac{1}{u}\), multiplying by \(u\) and using
\(V_+\le U_2(t)=\frac{3}{20}+\frac{3}{25u}\) and \(V_-=\frac{7}{20}\) gives
\[
\varphi_-\ge p(u):=\frac{22}{25}u-\frac3{20}u^2
-\frac12u^3\Bigl(1-\frac{u^2}{2}+\frac{u^4}{4}\Bigr),
\]
\[
\varphi_+\le\overline\varphi(u):=u-\frac7{20}u^2-\frac25u^3.
\]
Also \(A_{\mathrm{lo}}\ge\omega_c+\min\{\frac{u}{2},\frac{1}{5}\}\); since
\(\min\{\frac{u}{2},\frac{1}{5}\}\ge \frac{u}{2}-\frac{3u^3}{10}\) on \(0<u\le\frac{1}{\sqrt{5}}\), we have
\[
A_{\mathrm{lo}}\ge A_3(u):=\omega_c+\frac u2-\frac3{10}u^3.
\]
Moreover,
\[
f'(\varphi_+)g\le\frac{11}{50}(3u^2\overline\varphi^2+5\overline\varphi^4),\qquad
R_2+\cdots+R_5\le\frac{63}{100}u^7+\frac3{25}u^{10}.
\]
Also
\[
M_1t^2
=u^2\Bigl(\frac{8+3u^2}{(1+u^2)^2}-\omega_c\Bigr)
\le u^2\Bigl(\frac{8+3u^2}{(1+u^2)^2}-\frac{37}{80}\Bigr)=:M_*(u).
\]
Since \(t\ge\sqrt5>\sqrt3\), one has \(g_{\mathrm{der}}<0\), so the term
\(-g_{\mathrm{der}}\) and the positive \(V_-\)-terms in \(N_E^-\) may be
dropped when forming the lower bound below. Put
\[
\begin{aligned}
G_*(u):={}&6p(u)A_3(u)
-6\cdot\frac{11}{50}(3u^2\overline\varphi^2+5\overline\varphi^4)\\
&-6\Bigl(\frac{63}{100}u^7+\frac3{25}u^{10}\Bigr)
-\frac{24}{25}M_*(u).
\end{aligned}
\]
Then \(6N_E^-(t,\beta_0(t))\ge G_*(u)+\frac{24}{25}M_*(u)\). We prove
\(G_*(u)>0\).

Put \(H(u):=\frac{G_*(u)}{u}\) and decompose
\[
H=H_1-H_2-H_3-H_4,
\]
where
\[
H_1:=6\frac{p(u)}uA_3(u),\qquad
H_2:=6\cdot\frac{11}{50}\Bigl(3u\overline\varphi^2+5\frac{\overline\varphi^4}{u}\Bigr),
\]
\[
H_3:=6\Bigl(\frac{63}{100}u^6+\frac3{25}u^9\Bigr),\qquad
H_4:=\frac{24}{25}\frac{M_*(u)}u.
\]
Clearly \(H_3'>0\). Write \(\overline\varphi=ur\) with
\(r=1-\frac7{20}u-\frac25u^2\). For \(0<u\le\frac{1}{\sqrt{5}}\),
\[
r>0,\qquad
3r+2ur'=3-\frac74u-\frac{14}{5}u^2>0,\qquad
3r+4ur'=3-\frac{49}{20}u-\frac{22}{5}u^2>0.
\]
Hence both \(u\overline\varphi^2=u^3r^2\) and \(\frac{\overline\varphi^4}{u}=u^3r^4\) are increasing, so
\(H_2'\ge0\).

For \(H_1\), put \(a:=\frac{p(u)}{u}\). Since \(0<u\le\frac{1}{\sqrt{5}}\),
\[
a=\frac{22}{25}-\frac3{20}u-\frac12u^2\Bigl(1-\frac{u^2}{2}+\frac{u^4}{4}\Bigr),
\qquad
a'=-\frac3{20}-u\Bigl(1-u^2+\frac34u^4\Bigr)\le-\frac3{20},
\]
so \(a\le\frac{22}{25}\). Also
\(A_3\ge\frac{37}{80}\) and \(A_3'\le\frac{1}{2}\).
Therefore
\[
H_1'=6(a'A_3+aA_3')
<6\Bigl(-\frac3{20}\cdot\frac{37}{80}
+\frac{22}{25}\cdot\frac12\Bigr)<\frac94.
\]

For \(H_4\), put \(x=u^2\) and
\[
F(x):=\frac{8+3x}{(1+x)^2}-\frac{37}{80}.
\]
Then \(\frac{M_*}{u}=uF(x)\) and
\[
\frac{M_*}{u}'=F(x)+2xF'(x)
=\frac{8-15x-3x^2}{(1+x)^3}-\frac{37}{80}.
\]
For \(0\le x\le\frac{1}{5}\), put
\[
\gamma(x):=\frac{8-15x-3x^2}{(1+x)^3}.
\]
Its derivative is
\[
\gamma'(x)=\frac{3(x^2+8x-13)}{(1+x)^4}<0
\]
because \(x^2+8x-13\) is increasing and is negative at \(x=\frac{1}{5}\).
Thus
\[
\gamma(x)\ge \gamma\Bigl(\frac15\Bigr)>\frac{45}{16}.
\]
Thus
\[
\Bigl(\frac{M_*}{u}\Bigr)'>\frac{45}{16}-\frac{37}{80}=\frac{47}{20}.
\]
We have
\(H_4'>\frac{24}{25}\cdot\frac{47}{20}>\frac94\).
Since \(H_1'<\frac94\), it follows that \(H_4'>H_1'\).
Consequently
\[
H'=H_1'-H_2'-H_3'-H_4'<0,
\]
so \(H\) is strictly decreasing on \((0,\frac{1}{\sqrt{5}}]\).

At \(u=\frac{1}{\sqrt{5}}\), substitution gives
\(G_*(\frac{1}{\sqrt{5}})>\frac1{50}\).
Hence
\[
H(u)\ge H\Bigl(\frac1{\sqrt5}\Bigr)>\frac{\sqrt5}{50}>\frac1{50},
\]
and therefore \(G_*(u)=uH(u)>0\). Thus
\[
6N_E^-(t,\beta_0(t))
\ge G_*(u)+\frac{24}{25}M_*(u)
>\frac{24}{25}M_1t^2.
\]
Multiplying by \(\frac{25}{6}\) gives
\(25N_E^-(t,\beta_0(t))\ge4M_1(t,\beta_0(t))t^2\). For
\(0<\beta\le\beta_0(t)\), Lemma~\ref{lem:lemma3a} gives
\(N_E^-(t,\beta)\ge N_E^-(t,\beta_0(t))\) and
\(M_1(t,\beta)\le M_1(t,\beta_0(t))\); since \(M_2\le M_1\),
\[
25N_E^-(t,\beta)\ge4M_1(t,\beta_0(t))t^2
\ge4M_2(t,\beta)t^2.
\]
This completes the proof.
\end{proof}

\begin{lemma}\label{lem:master}
Let \(T>0\), \(0<\beta\le\frac15\), \(T\le\beta^{-\frac{1}{2}}\), and let
\(\Phi\in C^2((0,T])\cap C^1([0,T])\) satisfy
\(\Phi(0)=1\), \(\Phi'(0)=0\), \(\frac35w\le\Phi\le w\), and
\(h(t):=Q(\sqrt3t)-\Phi(t)>0\) for small \(t>0\). Let
\(N_\Phi=\mathcal R(\Phi)\), \(\bar N_\Phi=\frac{N_\Phi}{\beta^2}\). Assume
\[
\bar N_\Phi(t,\beta)\le\frac8{25},\qquad
\bar N_\Phi(t,\beta)\ge\frac4{25}M_2(t,\beta)t^2
\]
on \((0,T]\). Then \(Q(\sqrt3t)\ge\Phi(t)\) on \([0,T]\).
\end{lemma}

\begin{proof}
Suppose that \(h\) has a first positive zero \(r_0\le T\). On
\((0,r_0)\) we have \(h>0\), hence \(Q>\Phi>0\). Let
\[
F_0(u):=\beta u^3+u^5,\qquad
m_{\rm orig}(t):=\frac{F_0(Q(\sqrt3t))-F_0(\Phi(t))}
{Q(\sqrt3t)-\Phi(t)}.
\]
By the mean value theorem, \(m_{\rm orig}=3\beta\xi^2+5\xi^4\) for some
\(\xi\in(\Phi,Q)\).

We first show \(m_{\rm orig}>\alpha:=\omega_c\beta^2\). By (E3),
\(\Phi\ge\varphi_-=w-\beta V_+\ge\frac{3w}{5}\). On \(\mathcal D\) we have
\(t\le\beta^{-\frac{1}{2}}\), hence
\[
w^2=\frac1{1+t^2}\ge\frac{\beta}{1+\beta}\ge\frac{5\beta}{6}.
\]
Therefore
\[
m_{\rm orig}\ge3\beta\Phi^2
\ge3\beta\cdot\frac9{25}\cdot\frac{5\beta}{6}
=\frac9{10}\beta^2>\omega_c\beta^2=\alpha.
\]
Put \(m:=m_{\rm orig}-\alpha>0\).

Put \(w_1:=th\). Since \(Q\) solves \eqref{eq:Q} and
\(\mathcal R(Q)=0\), expanding \(\mathcal R(\Phi+h)\) gives
\[
w_1''=3tN_\Phi-3m\,w_1,\qquad w_1(0)=w_1'(0)=0.
\]
Let \(z_0\) solve \(z_0''=3tN_\Phi\), \(z_0(0)=z_0'(0)=0\). Because
\(m>0\) and \(w_1>0\) on \((0,r_0)\),
\(w_1''\le z_0''\), so \(w_1\le z_0\). The upper condition on
\(\bar N_\Phi\) yields
\[
z_0(t)\le\beta^2\frac{4}{25}t^3=:\beta^2\mathcal Z(t),
\]
and therefore \(Q\le\Phi+\frac4{25}\beta^2t^2\). Together with
\(Q\le w\) and \(V\ge V_-\), this gives \(Q\le q_+\). Hence
\[
m_{\rm orig}\le3\beta Q^2+5Q^4
\le3\beta q_+^2+5q_+^4,
\]
so \(m\le M_2\). Also \(q_+\ge Q>\Phi\ge\frac{3w}{5}\), and therefore
\[
M_2\ge3\beta\cdot\frac9{25}\cdot\frac{5\beta}{6}
-\omega_c\beta^2>0.
\]
Using \(m\le M_2\) and \(w_1\le\beta^2\frac4{25}t^3\), we obtain
\[
w_1''\ge3tN_\Phi-3M_2w_1
\ge3t\beta^2\Bigl(\bar N_\Phi-\frac4{25}M_2t^2\Bigr)\ge0.
\]
Thus \(w_1'\ge0\) and \(w_1\ge0\) on \((0,r_0)\). Since \(h>0\) near
\(0\), there is \(t_0>0\) with \(w_1(t_0)>0\); monotonicity gives
\(w_1(r_0)\ge w_1(t_0)>0\), contradicting \(w_1(r_0)=r_0h(r_0)=0\).
Hence \(h\ge0\) on \([0,T]\).
\end{proof}

Lemmas~\ref{lem:A} and~\ref{lem:B} show that the hypotheses of
Lemma~\ref{lem:master} hold on \([0,T(\beta)]\). The small-\(t\)
positivity of \(h\) follows from Lemma~\ref{lem:small}. Hence
\begin{equation}\label{eq:r1-comparison}
Q(\sqrt3t)\ge\Phi(t)\qquad(0\le t\le T(\beta)).
\end{equation}

\subsection{The tail-mass contradiction}\label{sec:tail}

By Proposition~\ref{prop:pohozaev}, Lemma~\ref{lem:moment}, and
Theorem~\ref{thm:globalcomp},
\[
M\le\frac{16\sqrt3}{\beta}R_1^3(\beta).
\]
On the other hand, Lemma~\ref{lem:tailext} and
\eqref{eq:r1-comparison} give
\[
M\ge\frac{16\sqrt3}{\beta}H_{T(\beta)}(\Phi),
\qquad
H_T(\Phi):=T^2\Phi(T)^2+2\Lambda\beta
\int_0^Tt^2\Phi(t)^2\,dt.
\]
Since \(\Phi=\varphi+\beta^2g\ge\varphi>0\), it suffices to prove
\[
H_{T(\beta)}(\varphi)>R_1(\beta)^3.
\]
Put \(V_+\) as in \eqref{eq:Vhatp} and
\[
\widetilde H_T(\beta):=
T^2\bigl(w(T)-\beta V_+(T)\bigr)^2
+2\Lambda\beta\int_0^Tt^2\bigl(w(t)-\beta V_+(t)\bigr)^2\,dt.
\]
Then \(H_T(\varphi)\ge\widetilde H_T(\beta)\).

\begin{lemma}\label{lem:rules}
For \(0<\beta\le\frac15\), with \(T=\beta^{-\frac{1}{2}}\),
\[
\widetilde H_T(\beta)>R_1(\beta)^3.
\]
\end{lemma}

\begin{proof}
Put \(u=T^{-1}\in(0,\frac{1}{\sqrt{5}}]\), \(\beta=u^2\), and
\[
I_2(T):=\int_0^T\frac{t^2}{1+t^2}\dd t=T-\arctan T,\qquad
J(T):=\int_0^Tt^2w(t)V_+(t)\dd t.
\]
Then
\[
\widetilde H_T(\beta)\ge T^2\bigl(w(T)-\beta V_+(T)\bigr)^2
+2\Lambda u^2\bigl(I_2(T)-2u^2J(T)\bigr).
\]
Also \(I_2(T)\ge u^{-1}-\frac{\pi}{2}+u(1-\frac{u^{2}}{3})\). Put \(x:=u^2-\omega_c u^4\in(0,1)\). The algebraic inequality
\[
\sqrt{1+x}\ge\frac{4+3x}{4+x}
\]
(equivalent to \((1+x)(4+x)^2\ge(4+3x)^2\), i.e. \(x^3\ge0\))
gives
\[
(1+x)^{-\frac{3}{2}}\le\frac{4+x}{(1+x)(4+3x)}
\le1-\frac32x+\frac{15}{8}x^2,
\]
where the last inequality follows from
\[
\Bigl(1-\frac32x+\frac{15}{8}x^2\Bigr)(1+x)\Bigl(1+\frac{3x}{4}\Bigr)
-\Bigl(1+\frac x4\Bigr)=\frac{x^3(69+45x)}{32}\ge0.
\]
Using \(\omega_c<\frac{1}{2}\) and \(u^2\le\frac{1}{5}\), this yields
\[
R_1(\beta)^3\le1-\frac32u^2+\frac{27}{10}u^4.
\]

\emph{The range \(T\ge6\).} Here \(V_+(T)\le U_3(T)\), and
\(V_+(t)\le U_3(t)\le\Lambda\) for \(t\ge6\). Since \(t^2w\le t\), \(V_+<\frac12\) on \([0,\sqrt5]\), and
\(V_+=\frac{3}{20}+\frac{3t}{25}\) on \([\sqrt5,6]\),
\[
J(6)\le\int_0^{\sqrt5}\frac t2\dd t
+\int_{\sqrt5}^6t\Bigl(\frac3{20}+\frac3{25}t\Bigr)\dd t
=\frac78+\frac{567}{50}-\frac{\sqrt5}{5}<12.
\]
and hence
\[
J(T)\le12+\frac{\Lambda}{2}(T^2-36).
\]
Writing \(L=\ln T\), we have
\[
T\bigl(w(T)-\beta V_+(T)\bigr)\ge
\frac1{\sqrt{1+u^2}}-\Lambda u+\frac52(L-1)u^2.
\]
Using \(\frac{1}{\sqrt{1+u^2}}\ge1-\frac{u^{2}}{2}\) and the above bounds in
\(\frac{\widetilde H_T-R_1^3}{\beta}\), we obtain
\[
\frac{\widetilde H_T-R_1^3}{\beta}\ge F_*(T),
\]
where, with \(b:=\frac52L-3\) and
\(C_*:=72\Lambda^2-48\Lambda-\frac{27}{10}\),
\[
F_*(T):=
\Bigl(5L-\Lambda(\Lambda+\pi)-\frac92\Bigr)
+u\Bigl[2\Lambda(1-b)+u\Bigl(b^2+C_*-\frac{2\Lambda}{3}u\Bigr)\Bigr].
\]
We show \(F_*(T)>0\) for \(T\ge6\). Put
\(b_0:=\frac52\ln6-3\). We have
\[
C_*>40,\quad C_*<42,\qquad
b_0>\frac{29}{20},\quad b_0<\frac32.
\]
Differentiating with respect to \(L\) gives
\[
\frac{dF_*}{dL}
=5+u\Bigl[2\Lambda\Bigl(b-\frac72\Bigr)
+u\Bigl(b(5-2b)-2C_*+2\Lambda u\Bigr)\Bigr].
\]
For \(b\ge b_0\), the function
\(H(b):=(2b^2-5b+2C_*)e^{-2L}\), with \(L=\frac25(b+3)\), satisfies
\[
H'(b)=e^{-2L}\Bigl(b\Bigl(8-\frac85b\Bigr)-\Bigl(5+\frac85C_*\Bigr)\Bigr)<0,
\]
because the quadratic attains its maximum \(5-\frac85C_*\) at \(b=\frac{5}{2}\).
Hence \(H(b)<\frac{7}{3}\), so
\((5b-2b^2-2C_*)u^2\ge-\frac{7}{3}\). If \(b\ge\frac{7}{2}\), the term
\(2\Lambda(b-\frac{7}{2})u\) is nonnegative; if \(b<\frac{7}{2}\), then
\[
2\Lambda\Bigl(b-\frac72\Bigr)u
\ge-\frac{2\Lambda}{6}\Bigl(\frac72-\frac{29}{20}\Bigr)
>-\frac56.
\]
Thus
\[
\frac{dF_*}{dL}>5-\frac56-\frac73>0.
\]
Put \(\mathcal F(\ell):=F_*(e^\ell)\); the preceding estimate says
\(\mathcal F'>0\). Hence the fundamental theorem gives, for \(T\ge6\),
\[
F_*(T)=\mathcal F(\ln T)
=\mathcal F(\ln6)+\int_{\ln6}^{\ln T}\mathcal F'(\ell)\,d\ell>F_*(6).
\]
At \(T=6\), one finds \(F_*(6)>0\).
Hence \(F_*(T)>0\) for all \(T\ge6\).

\emph{The range \(\sqrt5\le T\le6\).} Here \(u\in[\frac{1}{6},\frac{1}{\sqrt{5}}]\) and
\(V_+(T)\le U_2(T)=\frac{3}{20}+\frac{3T}{25}\). Since \(t^2w(t)\le t\),
the piecewise bounds for \(V_+\) give
\[
\begin{aligned}
J(2)&\le\int_0^{\frac{1}{\sqrt{3}}}\frac{t^4}{2}\,dt
+\int_{\frac{1}{\sqrt{3}}}^{2}t\Bigl(\frac58-\frac w2\Bigr)\,dt\\
&=\frac1{10\cdot3^{5/2}}+\frac{55}{48}
-\frac12\Bigl(\sqrt5-\frac2{\sqrt3}\Bigr)
<\frac58.
\end{aligned}
\]
Integrating from \(2\) to \(T\) yields
\[
J(T)\le\frac{T^3}{25}+\frac{3T^2}{40}+\frac1{120}.
\]
Put
\[
\begin{aligned}
D(u):={}&\Bigl(\frac1{\sqrt{1+u^2}}-\frac3{25}-\frac{3u}{20}\Bigr)^2
-\Bigl(\Bigl(1-\frac32u^2+\frac{27}{10}u^4\Bigr)
-2\Lambda\bigl(u+u^3-u^2\bigl(\frac{\pi}{2}+\frac{u^3}{3}\bigr)\bigr)\Bigr)\\
&-4\Lambda\Bigl(\frac u{25}+\frac{3u^2}{40}+\frac{u^4}{120}\Bigr).
\end{aligned}
\]
Then \(\widetilde H_T-R_1^3\ge D(u)\). Write
\(r=(1+u^2)^{-\frac{1}{2}}\) and \(s=r-\frac{3}{25}-\frac{3u}{20}\). We have
\(s>0\), \(s''<0\), and
\[
D''(u)=2(s'^2+ss'')+3-\frac{162}{5}u^2
+2\Lambda\Bigl(-\pi+6u-\frac{20}{3}u^3\Bigr)
-4\Lambda\Bigl(\frac3{20}+\frac{u^2}{10}\Bigr).
\]
On \([\frac{1}{6},\frac{1}{\sqrt{5}}]\), \(2(s'^2+ss'')<2s'^2\) and \(2s'^2<\frac{1}{2}\);
also \(3-\frac{162}{5}u^2\le\frac{21}{10}\). The maximum of
\(6u-\frac{20}{3}u^3\) is \(\frac{14}{3\sqrt5}\), which is less than \(\frac{21}{10}\);
hence the third term is less than \(2\Lambda(-\frac{26}{25})<-\frac{61}{25}\), and
the last is less than \(-\frac{3\Lambda}{5}<-\frac7{10}\). Combining these bounds
gives \(D''(u)<0\).
Thus \(D\) is concave. Substituting \(u=\frac16\) and \(u=\frac1{\sqrt5}\) gives
\[
D\Bigl(\frac16\Bigr)>\frac1{250},\qquad
D\Bigl(\frac1{\sqrt5}\Bigr)>\frac1{25}.
\]
Therefore \(D>0\) on \([\frac{1}{6},\frac{1}{\sqrt{5}}]\), hence
\(\widetilde H_T(\beta)>R_1^3\) on this range as well. This proves the
lemma.
\end{proof}

\begin{proof}[Proof of Theorem~\ref{thm:main}]
Let \(Q\) be a positive radial decaying solution of \eqref{eq:Q}. The
amplitude bound gives \(0<\beta\le\beta_*\), and Theorem~\ref{thm:upper}
gives \(0<\beta<\frac15\). By \eqref{eq:r1-comparison} and
Lemma~\ref{lem:rules},
\[
M\ge\frac{16\sqrt3}{\beta}H_T(\varphi),
\qquad
\frac{16\sqrt3}{\beta}H_T(\varphi)
>\frac{16\sqrt3}{\beta}R_1^3(\beta),
\]
and \(\frac{16\sqrt3}{\beta}R_1^3(\beta)\ge M\);
a contradiction. Thus no such \(Q\) exists. Rescaling \(u(x)=AQ(A^2|x|)\)
with \(A=u(0)>0\) and \(\beta=A^{-2}\) transfers the conclusion to
\eqref{eq:orig}.
\end{proof}

\section{The variational threshold and ground states}\label{sec:threshold}

Here we prove the second main result, Theorem~\ref{thm:threshold}, with the
notation $\mathcal S_\omega$, $\mathcal N_\omega$, $m_\omega^{\mathcal N}$,
$m_\infty$, $\omega_c^{\mathcal N}$ and $\Theta$ from
Section~\ref{sec:intro}. Set
\[
\mathcal J(u):=\mathcal S_\omega(u)-\frac12\mathcal N_\omega(u)
=\frac14\|u\|_4^4+\frac13\|u\|_6^6 .
\]
On the Nehari manifold $\mathcal N_\omega(u)=0$ this reduces to
$\mathcal S_\omega(u)=\mathcal J(u)$.

Two independent ingredients determine the threshold: a reverse inequality
obtained below from test functions, and the published results of Akahori,
Ibrahim, Kikuchi and Nawa \cite{AIKN2022}:
\begin{enumerate}[label=(P\arabic*)]
\item \cite[Proposition~1.1]{AIKN2022}: if $m_\omega^{\mathcal N}<m_\infty$
then a ground state (minimizer of $\mathcal S_\omega$ on the Nehari
manifold) exists;
\item \cite[Proposition~1.2]{AIKN2022}: $\omega\mapsto m_\omega^{\mathcal N}$
is nondecreasing on $(0,\infty)$;
\item \cite[Remark~1.1]{AIKN2022}: a ground state is, up to
phase and translation, a positive radial decaying solution of
\eqref{eq:orig};
\item \cite[Proposition~3.2]{AIKN2022}: for all $\omega\ge\omega_c^{\mathcal N}$
one has $m_\omega^{\mathcal N}=m_\infty$.
\end{enumerate}
Lemma~\ref{lem:flatcut} below will also show
$m_\omega^{\mathcal N}\le m_\infty$ for every $\omega>0$.

\subsection{Truncated Talenti bubbles and the Nehari projection}

For $\varepsilon>0$ put
\[
W_\varepsilon(x):=\varepsilon^{-1}W(\varepsilon^{-2}x),
\]
where $W(\rho)=(1+\frac{\rho^2}{3})^{-\frac{1}{2}}$ is the Talenti profile from
\eqref{eq:W}. Then $-\Delta W_\varepsilon=W_\varepsilon^5$, and
energy-critical scaling gives
\[
\|\nabla W_\varepsilon\|_2^2=\|W_\varepsilon\|_6^6=\Theta.
\]
Fix $\omega>0$ and $\delta>0$, and let $\chi=\chi_\delta$ be the radial
flat cutoff
\[
\chi_\delta(r):=
\begin{cases}
1,&0\le r\le\delta,\\
e^{-\sqrt\omega\,(r-\delta)},&r>\delta.
\end{cases}
\]
Set
\[
U_\varepsilon(x):=\chi_\delta(|x|)\,W_\varepsilon(x).
\]
The function $\chi_\delta$ is radial and Lipschitz, belongs to
$H^1(0,\infty)$, and satisfies $\chi_\delta(0)=1$. The construction
follows \cite[Section~3]{AIKN2022}; the flat exponential cutoff is chosen
here so that the energy expansion remains explicit.

We begin by recording the exact identity valid for a cutoff Talenti
bubble.

\begin{lemma}\label{lem:exactid}
For every radial Lipschitz cutoff $\chi$ with $\chi\in H^1(0,\infty)$,
$\chi(0)=1$, and absolutely convergent integrals,
\begin{equation}\label{eq:exactid}
\|\nabla(\chi W_\varepsilon)\|_2^2
=\int_{\R^3}\chi(|x|)^2W_\varepsilon(x)^6\,dx
+\int_{\R^3}|\nabla\chi(|x|)|^2W_\varepsilon(x)^2\,dx .
\end{equation}
Equivalently
\[
\|\nabla U_\varepsilon\|_2^2=L_6^{(2)}(\varepsilon)+K_2(\varepsilon),
\]
where
\[
L_6^{(2)}(\varepsilon):=\int_{\R^3}\chi(\varepsilon^2|y|)^2W(y)^6\,dy,
\qquad
K_2(\varepsilon):=12\pi\varepsilon^2\int_0^\infty\frac{\chi'(r)^2r^2}{r^2+3\varepsilon^4}\,dr .
\]
\end{lemma}

\begin{proof}
For smooth compactly supported $\chi$, the identity
$-\Delta W_\varepsilon=W_\varepsilon^5$ and integration by parts give
$\int\chi^2|\nabla W_\varepsilon|^2=\int\chi^2W_\varepsilon^6-2\int\chi W_\varepsilon\nabla\chi\cdot\nabla W_\varepsilon$.
Adding this to
$|\nabla(\chi W_\varepsilon)|^2=\chi^2|\nabla W_\varepsilon|^2
+2\chi W_\varepsilon\nabla\chi\cdot\nabla W_\varepsilon+W_\varepsilon^2|\nabla\chi|^2$
yields \eqref{eq:exactid}. For Lipschitz cutoffs we approximate in $H^1$ by
smooth compactly supported functions; the corner at $r=\delta$ gives no
boundary contribution. The change of variables $y=\frac{x}{\varepsilon^2}$ gives
the displayed forms.
\end{proof}

Using the exact identity of Lemma~\ref{lem:exactid}, the following lemma
describes the Nehari projection along the ray through \(U_\varepsilon\).

\begin{lemma}\label{lem:nehari}
For fixed $\omega>0$ and $U_\varepsilon\ne0$, put
\[
A_\varepsilon:=\|\nabla U_\varepsilon\|_2^2+\omega\|U_\varepsilon\|_2^2,\qquad
B_\varepsilon:=\|U_\varepsilon\|_4^4,\qquad
C_\varepsilon:=\|U_\varepsilon\|_6^6 .
\]
Then $A_\varepsilon,B_\varepsilon,C_\varepsilon>0$, and there is a unique
$t_\varepsilon>0$ with $\mathcal N_\omega(t_\varepsilon U_\varepsilon)=0$,
i.e.\ $t_\varepsilon^2A_\varepsilon-t_\varepsilon^4B_\varepsilon-t_\varepsilon^6C_\varepsilon=0$.
With $y_\varepsilon:=t_\varepsilon^2$,
\begin{equation}\label{eq:yeps}
y_\varepsilon=\frac{2A_\varepsilon}{B_\varepsilon+\sqrt{B_\varepsilon^2+4C_\varepsilon A_\varepsilon}}>0,
\qquad
\mathcal S_\omega(t_\varepsilon U_\varepsilon)
=\mathcal J(t_\varepsilon U_\varepsilon)
=\frac14B_\varepsilon y_\varepsilon^2+\frac13C_\varepsilon y_\varepsilon^3 .
\end{equation}
If $A_\varepsilon\to\Theta$, $B_\varepsilon\to0$ and
$C_\varepsilon\to\Theta$ as $\varepsilon\to0$, then $y_\varepsilon\to1$
and $t_\varepsilon\to1$.  Moreover
\[
m_\omega^{\mathcal N}\le\mathcal J(t_\varepsilon U_\varepsilon).
\]
\end{lemma}

\begin{proof}
Dividing $\mathcal N_\omega(tU_\varepsilon)=t^2A_\varepsilon-t^4B_\varepsilon-t^6C_\varepsilon$
by $t^2$ gives $A_\varepsilon-B_\varepsilon y-C_\varepsilon y^2$ with
$y=t^2>0$. This decreases strictly from $A_\varepsilon>0$ to $-\infty$,
so it has a unique positive root, namely \eqref{eq:yeps}. On
$\mathcal N_\omega=0$ one has $\mathcal S_\omega=\mathcal J$, and
$\mathcal J(tU_\varepsilon)=\frac14t^4B_\varepsilon+\frac13t^6C_\varepsilon$,
which yields \eqref{eq:yeps}. The last inequality is the definition of
$m_\omega^{\mathcal N}$.
\end{proof}

The Talenti profile obeys the elementary moment identities
\begin{equation}\label{eq:Wmoments}
\int_{\R^3}W^6\,dx=\Theta,\qquad \int_{\R^3}W^4\,dx=4\Theta,
\end{equation}
obtained by substituting $\rho=\sqrt3\tan\theta$.

For the flat cutoff the relevant norms and the projected energy admit the
following expansions.

\begin{lemma}\label{lem:flatcut}
Let $0<\omega<\infty$, $\delta>0$, $\chi=\chi_\delta$ and
$0<\varepsilon\le1$.  Then, with $E_{6,2},E_K,E_2,E_B,E_C$ satisfying
$E_K,E_2\ge0$,
\begin{align}
L_6^{(2)}(\varepsilon)&=\Theta+E_{6,2},
& |E_{6,2}|&\le\frac{36\pi\varepsilon^6}{\delta^3},\\
K_2(\varepsilon)&=12\pi\varepsilon^2\int_0^\infty\chi_\delta'(r)^2\,dr-E_K,
& 0\le E_K&\le\frac{18\pi\sqrt\omega\,\varepsilon^6}{\delta^2},\\
\|U_\varepsilon\|_2^2&=12\pi\varepsilon^2\int_0^\infty\chi_\delta(r)^2\,dr-E_2,
& 0\le E_2&\le8\Theta\varepsilon^4+\frac{36\pi\varepsilon^6}{\delta},\\
\|U_\varepsilon\|_4^4&=4\Theta\varepsilon^2+E_B,
& |E_B|&\le\frac{36\pi\varepsilon^4}{\delta},\\
\|U_\varepsilon\|_6^6&=\Theta+E_C,
& |E_C|&\le\frac{36\pi\varepsilon^6}{\delta^3}.
\end{align}
Moreover
\[
\int_0^\infty(\chi_\delta'^2+\omega\chi_\delta^2)\,dr=\sqrt\omega+\omega\delta,
\]
and with $\alpha_\delta:=12\pi(\sqrt\omega+\omega\delta)$,
\begin{equation}\label{eq:flat_J}
t_\varepsilon=\frac{4\Theta+(\alpha_\delta-4\Theta)\varepsilon^2}{4\Theta}+O(\varepsilon^4),
\qquad
\mathcal J(t_\varepsilon U_\varepsilon)
=\frac{\Theta}{3}+\bigl[6\pi(\sqrt\omega+\omega\delta)-\Theta\bigr]\varepsilon^2+O(\varepsilon^4).
\end{equation}
In particular $m_\omega^{\mathcal N}\le\frac{\Theta}{3}$ for every $\omega>0$.
\end{lemma}

\begin{proof}
Using \eqref{eq:Wmoments}, the substitution $y=\frac{x}{\varepsilon^2}$, and
$\chi_\delta\equiv1$ on $[0,\delta]$, we have
\[
L_6^{(2)}(\varepsilon)=\Theta-\int_{|y|\ge\frac{\delta}{\varepsilon^2}}(1-\chi_\delta(\varepsilon^2|y|)^2)W^6\,dy.
\]
Since $W^6\le27|y|^{-6}$, the tail is at most
$4\pi\int_R^\infty27r^{-4}\,dr=\frac{36\pi}{R^3}$ with $R=\frac{\delta}{\varepsilon^2}$,
which gives the first bound. For $K_2$, writing
$W_\varepsilon(r)^2=\frac{3\varepsilon^2}{r^2+3\varepsilon^4}$ gives
\[
K_2=12\pi\varepsilon^2\int_0^\infty\chi_\delta'^2\,dr
-36\pi\varepsilon^6\int_0^\infty\frac{\chi_\delta'^2}{r^2+3\varepsilon^4}\,dr.
\]
On $[\delta,\infty)$ we have $r^2+3\varepsilon^4\ge\delta^2$ and
$\int\chi_\delta'^2=\omega\int_\delta^\infty e^{-2\sqrt\omega(r-\delta)}dr=\frac{\sqrt\omega}{2}$,
so the second term is at most $\frac{18\pi\sqrt\omega\,\varepsilon^6}{\delta^2}$;
this gives the bound for $E_K$. Next,
\[
\|U_\varepsilon\|_2^2=12\pi\varepsilon^2\int_0^\infty\chi_\delta(r)^2\frac{r^2}{r^2+3\varepsilon^4}\,dr
=12\pi\varepsilon^2\int_0^\infty\chi_\delta^2\,dr-E_2,
\]
where $E_2=36\pi\varepsilon^6\int_0^\infty\frac{\chi_\delta^2}{r^2+3\varepsilon^4}\,dr$.
On $[0,\delta]$ the integral is at most $\frac{\pi}{2\sqrt3\,\varepsilon^2}$,
which contributes $8\Theta\varepsilon^4$; on $[\delta,\infty)$ it is at
most $\int_\delta^\infty r^{-2}dr=\frac{1}{\delta}$, contributing
$\frac{36\pi\varepsilon^6}{\delta}$. This proves the bound for $E_2$. Similarly,
\[
\|U_\varepsilon\|_4^4=\varepsilon^2\int_{\R^3}\chi_\delta(\varepsilon^2|y|)^4W^4\,dy
\]
together with $W^4\le9|y|^{-4}$ gives the bound for $E_B$ (the tail
integral is at most $4\pi\int_R^\infty9r^{-2}dr=\frac{36\pi}{R}$ with
$R=\frac{\delta}{\varepsilon^2}$), while the same estimate with $W^6\le27|y|^{-6}$
gives the bound for $E_C$.

Since $\int\chi_\delta'^2=\frac{\sqrt\omega}{2}$ and
$\int\chi_\delta^2=\delta+\frac{1}{2\sqrt\omega}$, we obtain
$\int(\chi_\delta'^2+\omega\chi_\delta^2)=\sqrt\omega+\omega\delta$,
the value appearing in Lemma~\ref{lem:1dsharp}. Consequently
$A_\varepsilon=\Theta+\alpha_\delta\varepsilon^2+O(\varepsilon^4)$,
$B_\varepsilon=4\Theta\varepsilon^2+O(\varepsilon^4)$ and
$C_\varepsilon=\Theta+O(\varepsilon^4)$. By Lemma~\ref{lem:nehari},
$t_\varepsilon$ is the unique positive root of the Nehari equation
$t_\varepsilon^2A_\varepsilon-t_\varepsilon^4B_\varepsilon-t_\varepsilon^6C_\varepsilon=0$.
Writing $t_\varepsilon=1+d\varepsilon^2+O(\varepsilon^4)$ and matching the
coefficient of $\varepsilon^2$ gives
$d=\frac{\alpha_\delta-4\Theta}{4\Theta}$. Substituting into
$\mathcal J=\frac14B_\varepsilon t_\varepsilon^4+\frac13C_\varepsilon t_\varepsilon^6$
gives the second formula in \eqref{eq:flat_J}. Letting $\varepsilon\to0$
yields $m_\omega^{\mathcal N}\le\frac{\Theta}{3}$.
\end{proof}

The following one-dimensional inequality is also needed.

\begin{lemma}\label{lem:1dsharp}
For every real $\chi\in H^1(0,\infty)$ with $\chi(0)=1$ and
$\chi(\infty)=0$,
\[
\int_0^\infty\bigl(\chi'^2+\omega\chi^2\bigr)\,dr
=\int_0^\infty\bigl(\chi'+\sqrt\omega\,\chi\bigr)^2\,dr+\sqrt\omega\ge\sqrt\omega,
\]
with equality if and only if $\chi'+\sqrt\omega\,\chi=0$ a.e., i.e.\
$\chi(r)=e^{-\sqrt\omega r}$.  For the flat cutoff one has
$\int_0^\infty(\chi_\delta'^2+\omega\chi_\delta^2)\,dr=\sqrt\omega+\omega\delta>\sqrt\omega$.
\end{lemma}

\begin{proof}
Completing the square in the first identity proves the inequality and the
equality case; direct integration yields the remaining statements.
\end{proof}

\subsection{The reverse threshold inequality}

The main step is the following reverse inequality.

\begin{theorem}\label{thm:reverse}
For every $0<\omega<\omega_c=\frac{3\pi^2}{64}$,
\[
m_\omega^{\mathcal N}<\frac{\Theta}{3}=m_\infty.
\]
Consequently
\[
\omega_c^{\mathcal N}\ge\frac{3\pi^2}{64}=\omega_c,
\]
and for every $0<\omega<\omega_c$ the equation \eqref{eq:orig} admits a
ground state, which is, up to phase and translation, a positive radial
decaying solution.
\end{theorem}

\begin{proof}
Fix $0<\omega<\omega_c$. Since $\sqrt{\omega_c}=\frac{\sqrt3\,\pi}{8}$ and
$\Theta=6\pi\sqrt{\omega_c}$, we have $\sqrt{\omega_c}-\sqrt\omega>0$.
Choose $0<\delta<\frac{\sqrt{\omega_c}-\sqrt\omega}{\omega}$, for instance
$\delta=\frac{\sqrt{\omega_c}-\sqrt\omega}{2\omega}$, and put
\[
\mu_0:=6\pi\bigl(\sqrt{\omega_c}-\sqrt\omega-\omega\delta\bigr)>0.
\]
Lemma~\ref{lem:flatcut} applied to the flat cutoff $\chi_\delta$ gives
\[
\mathcal J(t_\varepsilon U_\varepsilon)
=\frac{\Theta}{3}+\bigl[6\pi(\sqrt\omega+\omega\delta)-\Theta\bigr]\varepsilon^2+O(\varepsilon^4)
=\frac{\Theta}{3}-\mu_0\varepsilon^2+O(\varepsilon^4).
\]
Take $\varepsilon>0$ so small that the $O(\varepsilon^4)$ term is at most
$\frac{\mu_0\varepsilon^2}{2}$. Then
$\mathcal J(t_\varepsilon U_\varepsilon)<\frac{\Theta}{3}$, and hence
\[
m_\omega^{\mathcal N}\le\mathcal J(t_\varepsilon U_\varepsilon)
<\frac{\Theta}{3}=m_\infty.
\]
Since $0<\omega<\omega_c$ is arbitrary, $(0,\omega_c)$ is contained in
$\{\omega>0:m_\omega^{\mathcal N}<m_\infty\}$, so
$\omega_c^{\mathcal N}\ge\omega_c$. Existence of a ground state for each
such $\omega$ follows from \cite[Proposition~1.1]{AIKN2022}, and its
positivity and radial decay from (P3).
\end{proof}

\subsection{Proof of Theorem~\ref{thm:threshold}}

\begin{proof}[Proof of Theorem~\ref{thm:threshold}]
Let $(P)$ denote the assertion that \eqref{eq:orig} at $\omega=\omega_c$
has no positive radial decaying solution. Theorem~\ref{thm:main}
establishes $(P)$.

Assume first that $m_{\omega_c}^{\mathcal N}<m_\infty$. Then (P1)
produces a ground state at $\omega_c$; by (P3), after translating its
center to the origin, it becomes a positive radial decaying solution of
\eqref{eq:orig} at $\omega=\omega_c$, contrary to $(P)$. Thus $m_{\omega_c}^{\mathcal N}\ge m_\infty$. Since
$m_{\omega_c}^{\mathcal N}\le m_\infty$ by Lemma~\ref{lem:flatcut}, we
obtain $m_{\omega_c}^{\mathcal N}=m_\infty$. For $\omega>\omega_c$,
monotonicity (P2) gives
$m_\omega^{\mathcal N}\ge m_{\omega_c}^{\mathcal N}=m_\infty$, while
$m_\omega^{\mathcal N}\le m_\infty$, so $m_\omega^{\mathcal N}=m_\infty$
for every $\omega\ge\omega_c$. It follows that
$\{\omega>0:m_\omega^{\mathcal N}<m_\infty\}\subset(0,\omega_c]$, that is,
$\omega_c^{\mathcal N}\le\omega_c$. Combining this with
Theorem~\ref{thm:reverse} yields
$\omega_c^{\mathcal N}=\omega_c=\frac{3\pi^2}{64}$.

Now let $0<\omega<\omega_c$. The equality $\omega_c^{\mathcal N}=\omega_c$
and the definition of the supremum provide
$\omega_1\in(\omega,\omega_c)$ with $m_{\omega_1}^{\mathcal N}<m_\infty$.
By monotonicity (P2), $m_\omega^{\mathcal N}<m_\infty$, so (P1) yields a
ground state; by (P3) it is, up to phase and translation, a positive radial
decaying solution of \eqref{eq:orig}. At $\omega=\omega_c$, any ground
state would again yield, after translation, a positive radial decaying
solution by (P3), contradicting $(P)$; hence no ground state exists at
$\omega_c$. Finally,
once $\omega_c^{\mathcal N}=\omega_c$ is known, (P4) directly gives
$m_\omega^{\mathcal N}=m_\infty$ for every $\omega\ge\omega_c$, in
agreement with the monotonicity argument above.
\end{proof}

\subsection*{Concluding remarks}

Theorems~\ref{thm:main} and~\ref{thm:threshold} settle the endpoint and
threshold questions at the critical frequency $\omega_c$. The two proofs
are independent: the endpoint analysis relies on the comparison barrier
and the tail criterion, while the threshold identification comes from the
reverse inequality for truncated bubbles together with the variational
theory of \cite{AIKN2022}. They meet in the Nehari formulation.

It remains to discuss the scope of Theorem~\ref{thm:main}. That theorem
concerns positive radial decaying solutions. By the Gidas--Ni--Nirenberg
symmetry theorem \cite{GidasNiNirenberg1979}, any positive decaying
solution of \eqref{eq:orig} is radial about some point; hence restricting
to radial solutions does not omit an independent nonradial class of
positive decaying solutions. Sign-changing solutions and more general
classes are not addressed by the present analysis and remain open.

\end{document}